\documentclass{template_arxiv}

\usepackage{amsmath,amsfonts,amssymb,amsthm}
\usepackage{graphicx}
\usepackage[dvipsnames]{xcolor}
\usepackage{bm} 

\usepackage{pgfplots}
\pgfplotsset{compat=1.15}
\usepackage{mathrsfs}
\usetikzlibrary{arrows}
\usetikzlibrary{arrows.meta}

\newtheorem{maintheorem}{Theorem}
\newtheorem{mainproposition}[maintheorem]{Proposition}

\newtheorem{lemma}{Lemma}
\newtheorem{theorem}[lemma]{Theorem}
\newtheorem{proposition}[lemma]{Proposition}
\newtheorem{corollary}[lemma]{Corollary}
\newtheorem{conjecture}[lemma]{Conjecture}

\theoremstyle{definition}
\newtheorem{definition}[lemma]{Definition}
\newtheorem{remark}[lemma]{Remark}
\newtheorem{example}[lemma]{Example}

\newtheorem{exercise}[lemma]{Exercise}

\newcommand{\ds}{\displaystyle}

\newcommand{\N}{\mathbb{N}}
\newcommand{\Z}{\mathbb{Z}}
\newcommand{\Q}{\mathbb{Q}}
\newcommand{\R}{\mathbb{R}}

\newcommand{\Tcal}{\mathcal{T}}

\newcommand{\G}{\mathcal{G}}
\newcommand{\Ccal}{\mathcal{C}}
\newcommand{\eps}{\varepsilon}

\newcommand{\init}{\mathrm{Init}}

\newcommand{\card}{\mathrm{card}}
\newcommand{\len}{\mathrm{len}}

\newcommand{\lan}{\mathcal{L}}
\newcommand{\pref}{\mathrm{pref}}

\newcommand{\boul}{B}
\newcommand{\Barysh}{\mathcal{B}}
\newcommand{\ord}{\mathrm{ord}}

\title{Complexity of hypercubic billiards: a final theorem in the generic case}

\newcommand{\shorttitle}{Complexity of hypercubic billiards: a final theorem in the generic case}

\date{December 9, 2026}

\author[,1,2]{M\'elodie Andrieu}
\author[,3]{L\'eo Vivion}

\affil[1]{Laboratoire de Math\'ematiques Pures et Appliqu\'ees Joseph Liouville, Universit\'e du Littoral C\^ote d'Opale, France.}

\affil[2]{Centro de Modelamiento Matem\'atico, Universidad de Chile and IRL-CNRS 2807, Chile.}

\affil[3]{Department of Mathematics, University of Li\`ege, Li\`ege, Belgium}

\newcommand{\shortauthor}{M. Andrieu, L. Vivion}

\begin{document}

\maketitle

\begin{abstract}
In 1994, Arnoux, Mauduit, Shiokawa and Tamura conjectured an expression (a sum of binomial coefficients) for the complexity of every $d$-ary hypercubic billiard word generated by momenta with rationally independent coordinates. One year later, Baryshnikov established this expression under the additional assumption that the inverses of the momentum coordinates are also rationally independent. In this paper, we prove that Baryshnikov condition is necessary for the expression to hold.  We thus close the Arnoux--Mauduit--Shiokawa--Tamura conjecture, and provide a final theorem for the complexity of hypercubic billiard word in the generic case. Our proof relies on the introduction of quantum billiard words and their coincidence digraphs, which enable a fine combinatorial study of generalized diagonals.
\end{abstract}


\section{Introduction}

This paper is concerned with the subword complexity of infinite words that encode the possible trajectories of a billiard ball in a cube of dimension $d$, for $d \geq 1$.

\paragraph{Hypercubic billiard words.} Let $d \geq 1$. Given $x$ in such a cube and $\theta \in \R^d\backslash\{0\}$ (we will see that we lose no generality by assuming that the cube is $[0,1]^d$ and that $\theta$ has positive coordinates) such that the positive trajectory of a billiard ball launched from position $x$ with an initial momentum $\theta$ never hits an intersection of several faces, the \emph{hypercubic billiard word} $w(x,\theta)$ is the sequence in $\{1,\ldots,d\}^{\N}$ defined as follows:
its $n$-th letter is $i$ if and only if the $(n+1)$-th face of the cube hit by the ball is orthogonal to the $i$-th vector of the canonical basis of $\R^d$ (see Figure \ref{fig:billiard}).


\definecolor{rouge}{rgb}{1,0,0}
\definecolor{gris}{rgb}{0.3764705882352941,0.3764705882352941,0.3764705882352941}
\definecolor{vert}{rgb}{0,0.8,0}
\definecolor{orange}{rgb}{1,0.6,0.2}
\definecolor{bleu}{rgb}{0,0.2,0.8}


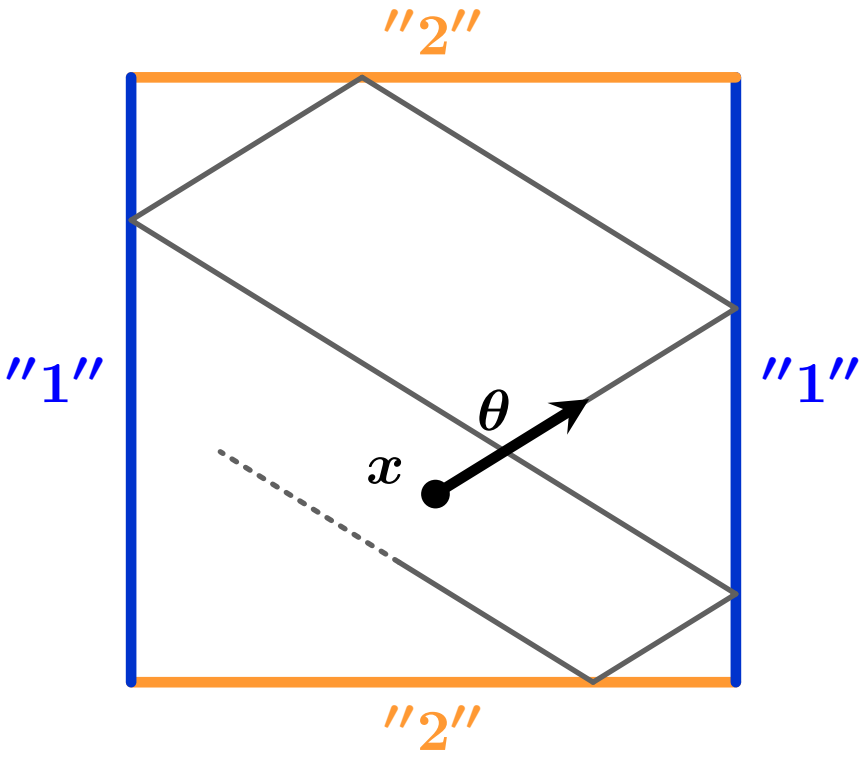
\begin{figure}[!h]
\begin{center}
\begin{tikzpicture}[line cap=round,line join=round,>=stealth,x=4cm,y=4cm]
\clip(-.225,-.15) rectangle (1.225,1.15);
\draw [line width=2pt, color=orange] (0,0)-- (1,0);
\draw [line width=2pt, color=bleu] (1,0)-- (1,1);
\draw [line width=2pt, color=orange] (1,1)-- (0,1);
\draw [line width=2pt, color=bleu] (0,1)-- (0,0);

\draw [line width=1pt,color=gris] (0.5032443779377416,0.311022130212822)-- (1,0.6180339887498948);
\draw [line width=1pt,color=gris] (1,0.6180339887498948)-- (0.38196601125010504,1);
\draw [line width=1pt,color=gris] (0.38196601125010504,1)-- (0,0.7639320225002106);
\draw [line width=1pt,color=gris] (0,0.7639320225002106)-- (1,0.14589803375031593);
\draw [line width=1pt,color=gris] (1,0.14589803375031593)-- (0.7639320225002091,0);
\draw [line width=1pt,color=gris] (0.7639320225002091,0)-- (0.4433818569265232,0.19811089742394455);
\draw [line width=1pt,dotted,color=gris] (0.4433818569265232,0.19811089742394455)-- (0.1474147733799961,0.3810286146068782);

\draw [->,line width=2pt] (0.5032443779377416,0.311022130212822) -- (0.7572681306014053,0.46801744330876277);
\draw [fill=black] (0.5032443779377416,0.311022130212822) circle (2.5pt);
\draw (0.42,0.35) node {$\large\bm{x}$};
\draw (0.6,0.45) node {$\large\bm{\theta}$};
\draw (-0.125,0.5) node {\textcolor{blue}{$\bm{''1''}$}};
\draw (1.125,0.5) node {\textcolor{blue}{$\bm{''1''}$}};
\draw (0.5,-0.075) node {\textcolor{orange}{$\bm{''2''}$}};
\draw (0.5,1.075) node {\textcolor{orange}{$\bm{''2''}$}};
\end{tikzpicture}
\caption{\label{fig:billiard} The billiard word associated with the trajectory of the picture starts with $w(x,\theta)=12112\ldots$}
\end{center}
\end{figure}

Hypercubic billiard words thus constitute a $d$-ary generalization of square billiard words, different from the much studied polygonal billiards, and an interesting example of zero-entropy subshift.

\paragraph{Complexity.} The subword complexity is the oldest and most studied notion of complexity for infinite words. By definition, the \emph{subword complexity}  of an infinite word $w \in \{1,\ldots,d\}^{\N}$ is the map that counts, for every $n \in \N$, the number of subwords of length $n$ that appear in $w$:
\[
    \begin{array}{rccl}
        p_w\colon & \N & \to & \N\\
        &n & \mapsto &\card \; \lan_n(w).
    \end{array}
\]
The notation $\lan(w)$ represents the language of $w$, that is, the set of all its finite subwords, and $\lan_n(w)$ the subset of all its subwords of length exactly $n$. For example, the words $121$, $211$  and $112$ are subwords of length $3$ of the billiard word of Figure \ref{fig:billiard}.
The subword complexity is a combinatorial refinement of the dynamical notion of \emph{topological entropy} \cite[Chapter~1]{Pytheas02}. 
In the remaining of the paper, and following most of the literature,  subword complexity will be simply called \emph{complexity}.

\paragraph{Origin of the problem.} The computation of the complexity of cubic and hypercubic billiard words has a long history, which traces back to the seminal work of Morse and Hedlund from the 40s, and to a conjecture by Rauzy from the 80s.

Indeed, for $d=2$, square billiard words generated by momenta with rationally independent coordinates (by \emph{rationally independent}, we mean linearly independent over $\Q$) essentially coincide with \emph{Sturmian words} (see the seminal paper \cite{MH40}, \cite{Mig91}, or the lecture notes \cite{And26})
which are, by definition, the words with complexity   $n \mapsto n+1$. Interestingly, this complexity  is \emph{minimal} for non eventually-periodic words, in the following sense:  if there exists $n$ such that $p_w(n) < n+1$, then the word $w$ is eventually periodic \cite{MH38}. 

In 1981, when investigating the properties of Sturmian words still satisfied by their various $d$-ary generalizations (among which, billiard words, but also Tribonacci and the future Arnoux-Rauzy words, natural codings of interval exchange transformations, etc.), Rauzy formulated the following conjecture.

\begin{conjecture}[Rauzy, 1981, \cite{Rau8283,Rau84,Rau85}]\label{conj:Rauzy}
The complexity of any cubic billiard word generated by a momentum $\theta\in\R^3$ with rationally independent coordinates is the function
\[
	n\mapsto n^2+n+1.
\]
\end{conjecture}

This conjecture was proved 10 years later by Arnoux, Mauduit, Shiokawa and Tamura with two independent proofs: a geometric argument in \cite{AMST94}, and an analytic one in \cite{AMST94b}.
In  turn, they conjectured the general expression of the complexity of hypercubic billiard words in arbitrary dimension.

\begin{conjecture}[Arnoux--Mauduit--Shiokawa--Tamura 1994, \cite{AMST94}]\label{conj:AMST}
Let $d\geq 1$. The complexity of any hypercubic billiard word generated by a momentum $\theta\in\R^d$ with rationally independent coordinates is the function
\begin{equation}\label{eq:hypercubic_complexity}
	n\mapsto\sum\limits_{k=0}^{\min(d-1,n)}k!\binom{d-1}{k}\binom{n}{k}.
\end{equation}
\end{conjecture}
(A quick calculus shows that this sum of binomial coefficients simplifies, as expected, into $n \mapsto n+1$ for $d=2$, and $n \mapsto n^2+n+1$ for $d=3$.)

\medskip

Conjecture~\ref{conj:AMST} was proven by Baryshnikov one year later, in 1995, with a different technique using linear programming theory, and under the additional assumption that the inverses of the momentum coordinates are also rationally independent. The case where this additional condition
is not met has been intensively investigated in the 2000s \cite{Bed03, Bed07, Bor07, Bed09}. (These works will be discussed in Section \ref{sect:main_results}.)

\begin{theorem}[Baryshnikov, 1995, \cite{Bar95}]\label{th:Bar95}
Let $d\geq 1$. Let $\theta \in \R^d$ whose coordinates are rationally independent, and whose coordinate inverses are also rationally independent. Then the complexity of any hypercubic billiard word generated by the momentum $\theta$ is
\[
	n\mapsto\sum\limits_{k=0}^{\min(d-1,n)}k!\binom{d-1}{k}\binom{n}{k}.
\]
\end{theorem}

In this paper, we prove that Baryshnikov's additional condition is necessary for the expression of the complexity \eqref{eq:hypercubic_complexity} to hold. We thus negatively close the Arnoux--Mauduit--Shiokawa--Tamura conjecture from 1994, and provide a final theorem for the complexity of hypercubic billiard words in the generic case.

%
%
\section{Main results and outline of the paper}\label{sect:main_results}

 We actually establish a stronger result that concerns the directional complexity $p_{\theta}$ and does not require the momentum $\theta$ to have rationally independent coordinates.

\begin{maintheorem}[Collapse in the directional complexity]\label{th:main_directional_complexity}
Let $d\geq 1$ and $\theta\in\R^d$ with nonzero coordinates. If $1/\theta_1,\ldots,1/\theta_d$ are rationally dependent, then there exists $n_0\in\N$ such that, 
for every $n< n_0$,
\begin{equation}\label{eq:directionalcomplexity}        p_\theta(n) = \sum\limits_{k=0}^{\min(d-1,n)}k!\binom{d-1}{k}\binom{n}{k}
    \end{equation}

and for every $n\geq n_0$,
    \[
        p_\theta(n) < \sum\limits_{k=0}^{\min(d-1,n)}k!\binom{d-1}{k}\binom{n}{k}.
    \]
\end{maintheorem}

We recall that the \emph{directional complexity} $p_{\theta}$ is the map that counts, for every $n \in \N$, the number of subwords that appear in at least one hypercubic billiard word generated by the momentum $\theta$: 

\[        \begin{array}{rccl}
        p_\theta\colon & \N & \to & \N\\
        & n & \mapsto & \card \; \lan_n(\theta)
    \end{array}
\]
where 
\[
    \lan_n(\theta) = \big\{u \in \lan_n(w), \; \text{$w$ hypercubic billiard word with direction $\theta$}\big\}.
\]
The \emph{directional language of} $\theta$ is then $\lan(\theta)= \bigcup_{n\in\N} \lan_n(\theta)$.
For every hypercubic billiard word $w$ with direction $\theta$, and for every $n \in \N$, we  clearly have $p_w(n) \leq p_{\theta}(n)$. It is well-known that when $\theta$ has rationally independent coordinates, this inequality becomes an equality (see Section \ref{sect:basics}).

\begin{remark} \label{rk:baryshnikov_fort} The converse of Theorem \ref{th:main_directional_complexity} is true. More precisely, if the coordinate inverses of  $\theta$ are rationally independent (and still with no assumption of rational independence on the coordinates themselves), then the equality \eqref{eq:directionalcomplexity} is satisfied for every $n \in \N$.
Although unstated in the original paper, this result comes from  \cite{Bar95}.  Indeed,  a careful reading of Baryshnikov's work shows that, to establish his main theorem (which is Theorem \ref{th:Bar95} above) he computes the  directional complexity $p_{\theta}$ using the sole assumption that the inverses of the coordinates of $\theta$ are rationally independent.
\end{remark}

Theorem \ref{th:main_directional_complexity} enables us to establish a final theorem for the complexity of hypercubic billiard words in the generic case.

\begin{maintheorem}[Final theorem for the complexity of hypercubic billiard words in the generic case]\label{th:main_subword_complexity}
Let $d\geq 1$. Let $w$ be a hypercubic billiard word in dimension $d$. The complexity of $w$ is
\[
    n\mapsto \sum\limits_{k=0}^{\min(d-1,n)}k!\binom{d-1}{k}\binom{n}{k}
\]
if and only if the letter frequencies of $w$ (or equivalently, the coordinates of any momentum generating $w$) are rationally independent and their inverses are also rationally independent.\\
Furthermore, if the letter frequencies or their inverses are rationally dependent, then
there exists $n_0 \in \N$ such that for every $n <n_0$, 
\[p_w (n) = \sum\limits_{k=0}^{\min(d-1,n)}k!\binom{d-1}{k}\binom{n}{k},\]

and for every $n \geq n_0$, 
\[p_w (n) < \sum\limits_{k=0}^{\min(d-1,n)}k!\binom{d-1}{k}\binom{n}{k}.\] 
\end{maintheorem}

Theorem \ref{th:main_subword_complexity} thus confirms

\begin{itemize}
\item[-] a work by B\'edaride from 2003, which shows that the two proofs by Arnoux--Mauduit--Shiokawa--Tamura~\cite{AMST94,AMST94b} are incorrect without additionally assuming that the inverses of the three coordinates of $\theta$ are rationally independent~\cite{Bed03}. 
\item[-] two independent works by B\'edaride and Borel from 2007, which prove that Rauzy's Conjecture~\ref{conj:Rauzy} is wrong for cubic billiard words generated by momenta whose three coordinate inverses are rationally dependent~\cite{Bed07, Bor07}.
\end{itemize}

At the same time, Theorem~\ref{th:main_subword_complexity} \emph{refutes} a further work by B\'edaride from 2009~\cite{Bed09}.
Building upon the (correct and interesting) observation that the second derivative of $n \mapsto \Barysh(n,d)$ can be expressed in terms of $\Barysh(n,d-2)$, where $\Barysh(n,d)$ is the binomial sum 
\begin{equation}\label{eq:binomial_sum}
    \Barysh(n,d) = \sum\limits_{k=0}^{\min(d-1,n)} k! \binom{d-1}{k} \binom{n}{k},
\end{equation}
 his work (wrongly) establishes that Baryshnikov's Theorem~\ref{th:Bar95} still holds if the coordinate inverses of $\theta$ are solely triplet-wise rationally independent (that is, for every subset $\{i,j,k\}\subseteq \{1,\ldots,d\}$ of cardinal $3$, the real numbers $1/\theta_i, 1/\theta_j, 1/\theta_k$ are rationally independent).

\begin{remark} Theorem~\ref{th:main_subword_complexity} also asserts that the complexity of hypercubic billiard words collapses when the coordinates of the momentum are rationally dependent. Although we expect this result to be known to specialists, we have been unable to find a reference for it in dimension $d \geq 4$. (For dimension $d=3$, however, precise estimates have been established in~\cite{Bed07,Bor07}.)
\end{remark}

We also recall the following exercise.

\begin{exercise}[Borel 2007 \cite{Bor07}, see also \cite{BBC26}] \label{conj:Borel}
Let $d\geq 1$ and $\theta\in\R^d$. Denote by $\delta$ the dimension of the $\Q$-linear space spanned by the coordinates of the momentum $\theta$. Prove or disprove that for every hypercubic billiard word $w$ generated by the momentum $\theta$, there exist two constants $c,C>0$ such that
\[
    cn^{\delta-1}\leq p_w(n)\leq Cn^{\delta-1}.
\] 
\end{exercise}

\medskip

The proof of Theorem~\ref{th:main_directional_complexity} relies on the next Proposition, which is at the core of our paper.

\begin{mainproposition}\label{prop:main} 
Let $d\geq 1$ and $\theta \in \R^d$ with nonzero coordinates. Assume that the inverses of the coordinates of $\theta$ are rationally dependent. Then there exists $n_0\in\N$ and a momentum $\theta' \in\R^d$ with  rationally independent coordinates and rationally independent coordinate inverses, such that 
\[
    \lan_{n_0}(\theta)\varsubsetneq\lan_{n_0}(\theta').
\]
\end{mainproposition}

\begin{remark}  It is already clear from Proposition~\ref{prop:main} that the main result of~\cite{Bed09} is false when $d \geq 4$. Indeed, let $\theta \in \R^d$ whose
\begin{itemize}
    \item[-] coordinates are rationally independent,
    \item[-] coordinate inverses are rationally dependent, but triplet-wise rationally independent.
\end{itemize}
Such momenta exist for every $d \geq 4$: an example is 
\[
    \theta=\big(1,1/\pi,1/\pi^2,\ldots,1/\pi^{d-2},1/(1+\pi+\pi^2)\big).
\]
Proposition~\ref{prop:main} asserts that we can find $\theta' \in \R^d$ whose
\begin{itemize}
    \item[-] coordinates are rationally independent,
    \item[-] coordinate inverses are rationally independent, 
\end{itemize}
such that $p_\theta \neq p_{\theta'}$. 
This non-equality contradicts~\cite[Theorem 1 and Corollary 1]{Bed09}.
\end{remark}

Finally, the proof of Proposition~\ref{prop:main} relies on the introduction of \emph{quantum billiard words} and their \emph{coincidence digraphs}, which makes possible a fine combinatorial study of the classical notion of generalized diagonals.

\paragraph{Outline of the paper.} In Section~\ref{sect:basics}, we present the basic properties of hypercubic billiard words that will be used in the paper. In Section~\ref{sect:proofs_main_thm}, we temporarily admit Proposition~\ref{prop:main} and prove Theorems~\ref{th:main_directional_complexity} and~\ref{th:main_subword_complexity}. In Section~\ref{sect:proof_Central_prop}, we introduce the  notions of quantum billiard words and their coincidence digraphs, establish some of their central properties, and use them to prove Proposition~\ref{prop:main}.




\section{Definition and basic properties of hypercubic billiard words}\label{sect:basics}

\subsection{Definitions}

\paragraph{Hypercubic billiards.} Let $d \geq 1$. In a cube of $\R^d$, we launch a ball (a mass point) from a position $x$ with an initial momentum $\theta \in \R^d\setminus\{0\}$.
The ball moves with constant speed along straight lines until it impacts a face. Then, the ball \emph{bounces}: its new momentum is the image of its momentum right before the impact by the reflection across the hyperplane that carries the impacted face. Note that since the faces are orthogonal, any product of such reflections commutes, and the new direction is well defined even if the ball hits a \emph{corner}, that is, an intersection of several faces.
The trajectory of the ball is thus always infinite.
Finally, up to adjusting the parameters $x$ and $\theta$, we can always assume that the billiard table is the unit cube $[0,1]^d$.

\paragraph{The set $\bm{\init(\theta)}$ and hypercubic billiard words.}

Let $\theta \in \R^d\setminus\{0\}$. We introduce $\init(\theta)$ as the set of all positions $x\in [0,1]^d$ such that a ball launched from $x$ with momentum $\theta$ never hits an intersection of several faces for positive time.  

\begin{proposition}
The set $\init(\theta)$ has Lebesgue measure $1$. As a consequence, it is dense in $[0,1]^d$. 
\end{proposition}

\begin{proof} The set $\init(\theta)$ has codimension $1$, since its complementary set is the backwards trajectory (that is, the trajectory for nonpositive time) of all intersections of several faces. Therefore, it has Lebesgue measure $1$ and is dense in $[0,1]^d$. \end{proof}

For $x \in \init(\theta)$, the \emph{hypercubic billiard word} $w(x,\theta)$ is the sequence of the faces hit by a ball, launched from $x$ with an initial momentum $\theta$, for positive time, in which the letter $i$ encodes the two faces orthogonal to $e_i$, the $i$-th vector of the canonical basis of $\R^d$. (We refer again to Figure \ref{fig:billiard} in Introduction.)
We thus have $w(x,\theta) \in \{1,\ldots,d\}^{\N}$. 
Observe that we did not defined (so far) hypercubic billiard words when $x \notin \init(\theta)$. This is due to the fact that there is no obvious good strategy, \emph{a priori}, to encode an impact on an intersection of several faces. For example, should a simultaneous impact on both faces $1$ and $2$ be encoded by $1$, $2$, $12$ or $21$?
In fact, the study of these pathological trajectories is at the core of the paper, and will be developed in Section~\ref{sect:proof_Central_prop}. As a foretaste, let us say that a simultaneous impact on several faces will be encoded neither by a letter nor by a word, but by a \emph{quantum state}. We will see that, on some occasions, quantum states are intertwined, and their \emph{determination} (that is, their transformation into a finite word) requires the study of a \emph{coincidence digraph}. 

Hypercubic billiard words will sometimes be called \emph{regular} hypercubic billiard words to emphasize their difference from quantum billiard words.

\subsection{Properties of hypercubic billiard words}

Hypercubic billiard words form an extremely interesting class of infinite words that enjoy numerous properties. For the sake of concision, we only present those needed to establish the main results of the paper.

First, when studying the class of hypercubic billiard words, we lose no generality by considering only those generated by momenta with \emph{positive coordinates}.
Indeed, if some coordinates of $\theta$ are zero, then the trajectory of the ball lives in a cubic billiard of dimension $\delta <d$. Thus, up to reducing the dimension, we lose no generality by assuming that $\theta$ has nonzero coordinates. Then, since any two parallel faces are encoded by the same letter, we can always assume, up to changing the starting position $x$ by one of its symmetric points by reflections across median hyperplanes, that $\theta$ has only positive coordinates.

With this convention, which we set for the remaining of the paper, the distance run, at time $t$ and in the direction $e_i$, by a ball launched from position $x=(x_1,\ldots,x_d) \in [0,1)^d$ is
\[
    x_i + t\theta_i.
\]
Therefore, since the billiard table is the unit cube $[0,1]^d$, $t$ is the time of the $k$-th impact on a face encoded by $i$ if and only if
\begin{equation}\label{eq:impact_formula}
    x_i + t\theta_i = k. 
\end{equation}
This expression is already sufficient to establish that the letter frequencies of any hypercubic billiard word with direction $\theta$ exist and are equal to
\begin{equation}\label{eq:letter_frequencies}
    f_i = \frac{\theta_i}{\sum_{j=1}^d \theta_j} 
\end{equation}
for every $i \in \{1,\ldots,d\}$. Indeed, a quick calculus shows that
\[
f_i = \underset{n\to\infty}{\lim} \; \frac{\big|\pref_n\big(w(x,\theta)\big)\big|_i}{n} = \underset{t\to\infty}{\lim} \; \frac{\big\lfloor x_i+t\theta_i\big\rfloor}{\sum_{j=1}^d\big\lfloor x_j+t\theta_j\big\rfloor} = \frac{\theta_i}{\sum_{j=1}^d \theta_j}.
\]
In this calculus, the first equality is the definition of the frequency of the letter $i$ (where $\pref_n(w)$ denotes the subword formed by the first $n$ letters of the infinite word  $w$, and $|\pref_n(w)|_i$ the number of occurrences of the letter $i$ it contains); and the last equality simply comes from the squeeze theorem.  

It follows from Expression~\eqref{eq:letter_frequencies} that the rational independence of the letter frequencies of $w$ and the rational independence of the coordinates of $\theta$ are equivalent. As a consequence, our main theorems~\ref{th:main_directional_complexity} and~\ref{th:main_subword_complexity} can  equivalently be formulated in terms of letter frequencies.

\smallskip

The next proposition and its quantum counterpart  (Proposition~\ref{prop:Uisprefix_quantum} in the sequel) will be used several times in our proofs. It will be of importance that the starting position can be chosen in the \emph{interior} of the hypercube.

\begin{proposition}\label{prop:uisprefix}
Let $\theta \in (\R_{>0})^d$ and $x \in \init(\theta)$. If $u \in \lan(w(x,\theta))$, then there exists $y \in \init(\theta) \cap (0,1)^d$ such that $w(y,\theta)$ starts with $u$.
\end{proposition}

\begin{proof}For $n \in \N$, denote by $t^n$ the time at which the face encoded by the $n$-th letter of $w(x,\theta)$ is hit. Since $x \in \init(\theta)$, the sequence $(t^n)_{n\in \N}$ is increasing. 
Let $m \in \N$ be the position of an occurrence of $u$ in $w(x,\theta)$. Denote by $z$ the position of the ball at time $t=(t^m  +t^{m-1})/2$ (if $m = 0$, we set $t^{m-1}=0$), and by $\theta_t$ the momentum of the ball at time $t$.  
 Then we have
 \begin{enumerate}
    \item $z \in (0,1)^d$ (indeed, otherwise  we would have $t \in \{t^n, \;n \in \N\}$); 
    \item  $z \in \init(\theta_t)$ (indeed, otherwise $x \notin \init(\theta)$); 
    \item $w(z,\theta_t)$ starts with $u$.
\end{enumerate}

Moreover, the momenta $\theta_t$ and $\theta$ only possibly differ by the signs of their coordinates. Thus, there exists $y \in [0,1]^d$ such that the trajectory of a ball launched with parameters $(y,\theta)$ is the reflection across some median hyperplanes of the trajectory of the ball launched with parameters $(z,\theta_t)$. In particular, we have $y \in \init(\theta) \cap (0,1)^d$, and $w(y,\theta)$ starts with $u$.
The proof of Proposition~\ref{prop:uisprefix} is complete.
\end{proof}

Finally, the study of hypercubic billiard words generated by momenta with rationally independent coordinates is of particular interest due to the following classical properties.

\begin{enumerate}
    \item The trajectory of a billiard ball launched with a momentum $\theta$  is dense in  $[0,1]^d$ if and only if $\theta$ has rationally independent coordinates.
    \item If $\theta$ has rationally independent coordinates, then any two hypercubic billiard words generated by momentum $\theta$ have the same language.
    \item The set of momenta $\theta$ with rationally independent coordinates has full Lebesgue measure in $\R^d$. 
\end{enumerate}

Note that the set of momenta $\theta$ whose coordinate inverses are rationally independent  also has full Lebesgue measure, and therefore the set of momenta $\theta$  whose coordinates are rationally independent and have rationally independent inverses has full Lebesgue measure in $\R^d$.

\subsection{Properties of the directional language $\lan(\theta)$}

Let $\theta \in (\R_{>0})^d$. We recall from Section~\ref{sect:main_results} that the language of hypercubic billiard words with direction $\theta$ is
\[
    \lan(\theta) = \bigcup\limits_{x \in \init(\theta)} \lan\big(w(x,\theta)\big).
\]

From this definition, we already see that:
\begin{enumerate}
    \item For every $u \in \lan(\theta)$, there exists $y \in \init(\theta)\cap (0,1)^d$ such that $w(y,\theta)$ starts with $u$. (This is an immediate consequence of Proposition~\ref{prop:uisprefix}.)
    \item The language $\lan(\theta)$ is \emph{factorial} (that is, every subword of a word in $\lan(\theta)$ also belongs to $\lan(\theta)$) and \emph{right-extendable} (that is, for every $u \in \lan(\theta)$, there exists a letter $i \in \{1,\ldots,d\}$ such that the concatenation $ui$ still belongs to $\lan(\theta)$).
    \item If $\theta$ has rationally independent coordinates, then for every $x \in \init(\theta)$, we have $\lan(w(x,\theta)) = \lan(\theta)$. 
\end{enumerate}

The next lemma  establishes that any word in the directional language $\lan(\theta)$ also belongs to neighboring directional languages. It will be used to prove Proposition~\ref{prop:main}. Its corollary is used in the proofs of Theorems~\ref{th:main_directional_complexity} and~\ref{th:main_subword_complexity}.

\begin{lemma}\label{lemmaIV:sort_of_continuity}
    Let $d \geq 1$ and $\theta \in (\R_{>0})^d$. Then for every $n \in \N$, there exists $\eps>0$ such that for every momentum $\theta' \in \boul(\theta,\eps)$, we have $\lan_n(\theta) \subseteq \lan_n(\theta')$.
\end{lemma}

\begin{proof}
Let $n\in\N_{>0}$ (the case $n=0$ is trivial). We first prove that for every $u\in\lan_n(\theta)$, there exists $\eps_u>0$ such that, for every $\theta'\in \boul(\theta,\eps_u)$, the word $u$ belongs to $\lan_n(\theta')$. By taking $\eps=\min_{u\in\lan_n(\theta)}(\eps_u)$, which is positive since $\lan_n(\theta)$ contains only finitely many words, we will have that for every $\theta'\in \boul(\theta,\eps)$, $\lan_n(\theta)\subseteq\lan_n(\theta')$. This will conclude the proof.

\medskip

Let $u \in\lan_n(\theta)$. By Proposition \ref{prop:uisprefix},  there  exists $x=(x_1,\ldots,x_d)\in\init(\theta)\cap (0,1)^d$ such that the billiard word $w(x,\theta)$ starts with $u$. Denote by $t^1<t^2<\ldots<t^n$ the impact times on the first $n$ faces of a ball launched with initial parameters $(x,\theta)$. 
(These inequalities are strict since $x \in \init(\theta)$.)
For every $i\in\{1,\ldots,d\}$, denote also by $T_i$ the time on which a face encoded by $i$ is hit for the $(|u|_i+1)$-th time by a ball with initial parameters $(x,\theta)$. (We recall that $|u|_i$ denotes the number of occurrences of the letter $i$ in $u$.) Again, since $x\in\init(\theta)$, we have the strict inequality $t^n<T_i$, for every $i\in\{1,\ldots,d\}$. 

Now, observe that if a ball launched with parameters $(x,\theta)$ hits a face encoded by the letter $i$ for the $m$-th time at time $t$, then  a ball launched with parameters $(y,\theta')$ will hit a face encoded by $i$ for the $m$-th time at time 
\begin{equation}\label{eq:prooflemmaIVdelay}
\tau=\frac{\theta_i}{\theta'_i}\cdot t + \frac{x_i-y_i}{\theta'_i}. 
\end{equation}
Indeed,  $t$ satisfies the equation $x_i+t\theta_i=m$ while $\tau$ satisfies the equation $y_i+\tau\theta'_i=m$. Expression~\eqref{eq:prooflemmaIVdelay} immediately follows from these two equations.

Given an initial position $y\in[0,1)^d$ and a momentum $\theta'\in(\R_{>0})^d$, we define for every $1\leq k\leq n$, and every $i\in\{1,\ldots,d\}$, the times
\[
    \tau^k(y,\theta')=\frac{\theta_{i_k}}{\theta'_{i_k}} \cdot t^k+\frac{y_{i_k}-x_{i_k}}{\theta'_{i_k}} \quad\text{ and }\quad \Tcal_i(y,\theta')=\frac{\theta_i}{\theta'_i} \cdot T_i+\frac{y_i-x_i}{\theta'_i},
\]
where $i_1,\ldots,i_n$ denote the first $n$ faces hit by a ball launched with parameters $(x,\theta)$, which are exactly the letters forming the word $u$. Since this ball hits a face encoded by $i_k$ at time $t^k$, say for the $m_k$-th time, it follows from Equality~\eqref{eq:prooflemmaIVdelay} that $\tau^k$ is the time at which a ball launched with parameters $(y,\theta')$ hits a face $i_k$ for the $m_k$-th time. Similarly, $\Tcal_i$ is the time at which a ball launched from $(y, \theta')$ hits a face encoded by $i$ for the $(|u|_i+1)$-th time.

Since the expressions of $(\tau^k(y,\theta'))_{1\leq k\leq n}$ and $(\Tcal_i(y,\theta'))_{1\leq i\leq d}$ depend continuously on $y$ and $\theta'$, and that they are respectively equal to the times $(t^k)_{1\leq k\leq n}$ and $(T_i)_{1\leq i\leq d}$ when $(y,\theta')=(x,\theta)$, it follows from the strict inequalities
\[
    t^1<t^2<\ldots <t^n< \min(T_i, \;1\leq i\leq d)
\]
that there exists $\eps_u>0$ such that:
\begin{enumerate}
    \item $\boul((x,\theta),\eps_u)\subseteq[0,1)^d\times (\R_{>0})^d$;
    \item and for every $(y,\theta') \in \boul((x,\theta),\eps_u)$, the following inequalities hold:
    \begin{equation}\label{eq:prooflemmaIVdateorder}
        \tau^1(y,\theta')<\tau^2(y,\theta')<\ldots <\tau^n(y,\theta')< \min(\Tcal_i(y,\theta'), \; 1\leq i\leq d).
    \end{equation}
\end{enumerate}

We claim that for every $\theta'\in \boul(\theta, \eps_u)$, we have $u\in\lan(\theta')$. Indeed, by density of $\init(\theta')$ in $[0,1]^d$, we can find $y\in \boul(x,\eps_u) \cap \init(\theta)$. Since $(y,\theta')$ lies in $\boul((x,\theta),\eps_u)$, Inequalities~\eqref{eq:prooflemmaIVdateorder} ensure that a ball launched with parameters $(y,\theta')$ hits the same first $n$ faces, and in the same order, as a ball launched with    parameters $(x,\theta)$. Therefore, the parameters $(y, \theta')$ define a billiard word $w(y,\theta')$ that starts with $u$. Hence $u \in \lan(\theta')$. The proof of Lemma~\ref{lemmaIV:sort_of_continuity} is complete.
\end{proof}

\begin{corollary}\label{coro:collapses_remain}
Let $d \geq 1$ and $\theta \in (\R_{>0})^d$. Then for every $n\in\N$, we have
\[
    p_\theta(n) \leq \sum\limits_{k=0}^{\min(d-1,n)} k! \binom{d-1}{k} \binom{n}{k}.
\]
Furthermore, if there exists $n_0 \in \N$ for which this inequality is strict, then the inequality remains strict for every $n \geq n_0$.
\end{corollary}

\begin{proof}
  Let $n\in \N$. We know from Lemma~\ref{lemmaIV:sort_of_continuity} that there exists $\eps>0$ such that for every $\theta' \in \boul(\theta,\eps)$, 
  \begin{equation}\label{eq:corolemmaIV_inclusion}
    \lan_n(\theta) \subseteq \lan_n(\theta'). 
  \end{equation}
  This nonempty open ball contains momenta $\theta'$ with rationally independent coordinates and rationally independent coordinates inverses, for the set of such $\theta'$ has full Lebesgue measure. Thus,
  \begin{equation}\label{eq:corolemmaIV_inequality}
    p_\theta(n) \leq p_{\theta'}(n) = \sum\limits_{k=0}^{\min(d-1,n)} k! \binom{d-1}{k} \binom{n}{k}      
 \end{equation}
 (where the last equality comes from Theorem~\ref{th:Bar95}). The first assertion is proven.

 Now, assume furthermore that that there exists an integer $n_0$, with $n_0 \leq n$, such that the first inequality in~\eqref{eq:corolemmaIV_inequality} is strict. Then, by cardinality, there exists $u \in \lan_{n_0}(\theta')\setminus \lan_{n_0}(\theta)$. 
But by extendability of $\lan(\theta')$, there exists $s\in\{1,\ldots,d\}^{n-n_0}$ such that the concatenation $us$ belongs to $\lan_n(\theta')$. Meanwhile, by factoriality of $\lan(\theta)$, $us$ cannot belong to $\lan_n(\theta)$. The inclusion~\eqref{eq:corolemmaIV_inclusion} is thus strict, and so is the inequality~\eqref{eq:corolemmaIV_inequality}. 
\end{proof}




\section{Proofs of Theorems~\ref{th:main_directional_complexity} and~\ref{th:main_subword_complexity} from Proposition~\ref{prop:main}} \label{sect:proofs_main_thm}

We temporarily admit Proposition~\ref{prop:main}, and derive the proofs of Theorems~\ref{th:main_directional_complexity} and~\ref{th:main_subword_complexity}.
For conciseness, we still denote
\[
    \Barysh(n,d) = \sum\limits_{k=0}^{\min(d-1,n)} k! \binom{d-1}{k} \binom{n}{k}.
\]

\subsection{Proof of Theorem~\ref{th:main_directional_complexity}}

Let $d\geq 1$ and $\theta\in\R^d$ with nonzero coordinates. (We recall that we lose no generality by assuming that $\theta$ has positive coordinates.) Assume that $1/\theta_1,\ldots,1/\theta_d$ are rationally dependent. Then by Proposition \ref{prop:main}, there exists $n_1\in\N$ and $\theta'\in\R^d$ with rationally independent coordinates
and rationally independent coordinate inverses, such that $\lan_{n_1}(\theta)\varsubsetneq\lan_{n_1}(\theta')$. We thus have
\[
    p_\theta(n_1) < p_{\theta'}(n_1). 
\]
It then follows from Corollary \ref{coro:collapses_remain} that there exists $n_0 \leq n_1$ such that, for every $n < n_0$ we have $p_\theta(n)= \Barysh(n,d)$, while for every $n \geq n_0$ we have $p_\theta(n)< \Barysh(n,d)$.
The proof of Theorem~\ref{th:main_directional_complexity} is complete.

\subsection{Proof of Theorem~\ref{th:main_subword_complexity}}

Let $d\geq 1$, and let $w$ be a hypercubic billiard word in dimension $d$. Let $\theta \in \R^d$ and $x \in \init(\theta)$ such that $w = w(x,\theta)$. We recall that, up to modifying $x$, we can change the signs of the coordinates of $\theta$ so that they are all nonnegative.

Observe that Theorem~\ref{th:main_subword_complexity} breaks down into the following three assertions:
\begin{enumerate}
    \item If $\theta$ has rationally independent coordinates and rationally independent coordinate inverses, then $p_w(n)= \Barysh(n,d)$ for all $n \in \N$.

    \item If the coordinates of $\theta$ are nonzero and their inverses are rationally dependent, then there exists $n_0 \in \N$ such that, for every $n < n_0$, we have $p_w(n) = \Barysh(n,d)$, and for every $n \geq n_0$, we have $p_w(n) < \Barysh(n,d)$.

    \item If the coordinates of $\theta$ are rationally dependent, then there exists $n_0 \in \N$ such that, for every $n < n_0$, we have $p_w(n) = \Barysh(n,d)$, and for every $n \geq n_0$, we have $p_w(n) < \Barysh(n,d)$.
\end{enumerate}

\smallskip

Assertion 1 is Baryshnikov's Theorem~\ref{th:Bar95}. Assertion 2 comes from Theorem~\ref{th:main_directional_complexity} and Lemma~\ref{lemma:sublemma-PWcollapse} below.

\begin{lemma}\label{lemma:sublemma-PWcollapse}
If there exists $n_1$ such that $p_w(n_1)<p_\theta(n_1)$, then for every $n\geq n_1$, we have $p_w(n)<p_\theta(n)$. 
\end{lemma}

\begin{proof}
Let $n \geq n_1$. It follows from the strict inequality $p_w(n_1)<p_\theta(n_1)$ that $\lan_{n_1}(w) \varsubsetneq \lan_{n_1}(\theta)$. Using the right-extendability of $\lan(\theta)$ and the factoriality of $\lan(w)$  as in the  proof of Corollary~\ref{coro:collapses_remain}, we thus have $\lan_ n(w) \varsubsetneq \lan_n(\theta)$, hence $p_w(n) < p_\theta(n)$. 
\end{proof}

\noindent Indeed, it suffices to set $n_0 = \min(n_1, n_2)$, where $n_1$ is the minimal $n \in \N$ such that $p_w(n) < p_\theta(n)$ if such an $n$ exists, or $\infty$ otherwise, and $n_2 \in \N$ is given by Theorem~\ref{th:main_directional_complexity}.

\medskip

It thus remains to prove Assertion 3. 
First, observe that if $\theta$ has some zero coordinates, then it is a hypercubic billiard word in dimension $\delta <d$ (where $\delta$ is the number of nonzero coordinates). Thus, by Corollary~\ref{coro:collapses_remain} and Pascal's triangle, 
we already have
\[p_w(n) \leq \Barysh(n,\delta)<\Barysh(n,d),\] for every $n \in \N_{>0}$. Now, assume that $\theta$ has nonzero coordinates. First, observe that if  there exist $i\neq j \in \{1,\ldots,d\}$ such that $\theta_i$ and $\theta_j$ are rationally dependent, then $\theta_i/\theta_j \in \Q$, and $1/\theta_i$ and $1/\theta_j$ are also rationally dependent. The desired inequality then follows from Assertion 2. 

Now, assume that the coordinates of $\theta$ are rationally dependent, but pairwise rationally independent (note that this implies $d \geq 3$). We first prove the following lemma.

\begin{lemma}\label{lemma:sublemmaProofTheoremB}

We have $\lan(w(x,\theta))  \neq \lan(\theta)$.  
\end{lemma}

We are going to use the following proposition by Borel.

\begin{proposition}[\cite{Bor07} Theorem~2, reformulated with our notations]\label{prop:Borel_dichotomy}
Let $d \geq 3$ and $\theta \in \R^d$ whose coordinates are rationally dependent but pairwise rationally independent. Let $x,y \in \init(\theta)$. Then we have the following dichotomy:
\begin{itemize}
    \item[-] either $\lan(w(x,\theta)) \cap \lan(w(y,\theta))$ is finite,
    \item[-] or $\lan(w(x,\theta))=\lan(w(y,\theta))$.
\end{itemize}
Moreover, the first case occurs for almost every $(x,y) \in \init(\theta)\times\init(\theta)$.
\end{proposition}

\begin{proof}[Proof of Lemma~\ref{lemma:sublemmaProofTheoremB}] By contradiction, assume that  $\lan(w(x, \theta)) = \lan(\theta)$. Thus, for every $y \in \init(\theta)$, we have
\[
    \lan(w(y, \theta)) \cap \lan(w(x, \theta)) = \lan(w(y, \theta)) \cap \lan(\theta) = \lan(w(y, \theta)),
\]
which is infinite (indeed, it contains words of any length). 
It follows from Proposition~\ref{prop:Borel_dichotomy} that for every $y \in\init(\theta)$, we have  $\lan(w(y,\theta)) = \lan(w(x, \theta))$. But then, for every \emph{pair} $y,y' \in \init(\theta)$, we have $\lan(w(y,\theta)) = \lan(w(x, \theta)) = \lan(w(y',\theta))$. This contradicts the second assertion of Proposition \ref{prop:Borel_dichotomy}. Therefore, we have $\lan(w(x,\theta)) \neq \lan(\theta)$, and Lemma \ref{lemma:sublemmaProofTheoremB} is proven.
\end{proof}

It follows from Lemma~\ref{lemma:sublemmaProofTheoremB} that there exists $n \in \N$ such that $p_w(n) < p_{\theta}(n)$. Denote by $n_1 \in \N$ the minimal such $n$, by $n_2$ the minimal integer $n$ such that $p_{\theta}(n) < \Barysh(n,d)$ if it exists, or $n_2=\infty$ otherwise, and finally, let $n_0 = \min(n_1,n_2) \in \N$.
It follows from Lemma~\ref{lemma:sublemma-PWcollapse} and Corollary~\ref{coro:collapses_remain} that for every $n < n_0$, we have $p_{w}(n) = \Barysh(n,d)$, and for every $n \geq n_0$, 
we have $p_{w}(n) < \Barysh(n,d)$.

The proofs of Assertion 3 and Theorem~\ref{th:main_subword_complexity} are complete.


\section{Proof of Proposition~\ref{prop:main}}
\label{sect:proof_Central_prop}

The proof of Proposition~\ref{prop:main} relies on the new notion of quantum billiard words and their coincidence digraphs, and on three key lemmas (Lemmas~\ref{lemmaI:RDeffect}, \ref{lemmaII:langage_et_ordre}, and~\ref{lemmaIII:Unordered_still_in_vicinity}).  This section is organized as follows. First, we introduce the notions of quantum billiard words and coincidence digraphs. Second, we state and explain the three key lemmas. Third, admitting that these lemmas are true, we establish Proposition~\ref{prop:main}. Finally, we prove the three key lemmas.

\subsection{Quantum billiard words and coincidence digraphs: definition and first properties}

\subsubsection{Quantum billiard words}

As announced in Section \ref{sect:basics}, the trajectory of a billiard ball whose starting position does not belong to $\init(\theta)$ (that is, a trajectory that hits at least once an intersection of several faces) will be encoded by ``quantum billiard words''. The notion of quantum billiard words relies on the classical notion of abelian equivalence: two finite words $u$ and $v$ are said \emph{abelian equivalent} if they are anagrams. (For example, \texttt{astronomer} and \texttt{moonstarer} are abelian equivalent.)

\begin{definition}\label{def:infinite_quantum_word} Let $\theta \in (\R_{>0})^d$ and $x \notin \init(\theta)$. The \emph{infinite quantum billiard word} $W(x,\theta)$ is the sequence of the faces hit, for positive time, by a ball launched from $x$ with an initial momentum $\theta$, in which an intersection of several faces $i_1,\ldots,i_k$ is encoded by the abelian class of equivalence $\overline{i_1\cdots i_k}$ (which is called a \emph{quantum state}).
\end{definition}

Clearly, a quantum state cannot contain two occurrences of a same letter. (Indeed, the ball cannot intersect two distinct, parallel faces at the same time.) 
It follows from its definition that an infinite quantum billiard word $W$ is a class, containing at least two elements, of infinite words over the alphabet $\{1,\ldots,d\}$. These infinite words are called \emph{determinations} of $W$. To construct a determination $w \in W$, we need to ``desabelianize" every quantum state appearing in $W$, that is, to choose one representative in every abelian class of equivalence appearing in $W$. 

\begin{example}\label{ex:initial_ex_quantum}
 Let $d=2$, $\theta=(1,1)$, and $x=(0,0)$. A billiard ball launched with initial parameters $(x,\theta)$ will indefinitely go forth and back between the bottomleft and toprightcorner of the unit square of $\R^2$. This trajectory is encoded by the infinite quantum word $W = \overline{12} \; \overline{12} \; \overline{12} \; \overline{12} \; \overline{12}\ldots$, where  $\overline{12}$ is the abelian class containing the two finite words $12$ and $21$.  Note that  $W$ has infinitely many quantum states (in fact, it is even made exclusively of quantum states). As a consequence, $W$ admits an uncountable number of determinations, including, for example, the four following infinite words:
\[
    \begin{array}{ll}
    w_1 = 1212121212\ldots, & \qquad w_2 = 2121212121\ldots,\\
    w_3 = 1221212121\ldots, & \qquad  w_4 = 1221122112\ldots
    \end{array}
\]
\end{example}

A \emph{finite quantum billiard word} with direction $\theta$ is a finite portion of an infinite quantum billiard word with direction $\theta$, in which it is \emph{forbidden to cut a quantum state}. Therefore, a finite quantum billiard word encodes the trajectory of a billiard ball during a finite period of time of the form $(t_1,t_2]$, with $t_1<t_2$. 

\begin{example}[Continuing Example~\ref{ex:initial_ex_quantum}]\label{ex:finite_quantum_words}  In dimension $d=2$, $\overline{12}$ and $\overline{12} \; \overline{12}$ are finite quantum billiard words generated by the starting position $x=(0,0)$ and direction $\theta =(1,1)$, but $1$ and $\overline{12} \; 2$ are not.
\end{example}

Note that contrary to infinite quantum billiard words, a finite quantum billiard word may not have quantum states. In this case, the finite quantum billiard word has a unique determination.

\smallskip

The next proposition is the quantum counterpart of Proposition \ref{prop:uisprefix}. It will be used extensively in our proofs.

\begin{proposition}\label{prop:Uisprefix_quantum}
Let $\theta \in (\R_{>0})^d$. If $U$ is a finite quantum billiard word with direction $\theta$, then there exists $x \in (0,1)^d$ such that the infinite quantum billiard word $W(x,\theta)$ starts with $U$.
\end{proposition}

\begin{proof} The proof is similar to that of Proposition~\ref{prop:uisprefix}. We critically use the fact that a finite quantum word does not cut quantum states.
\end{proof}

Given a finite or infinite quantum billiard word $W$, we will be interested in the subset of its ``ordered'' determinations. 

\begin{definition}\label{def:ordered_determination} We say that $w \in W$ is an \emph{ordered determination} of $W$ if it can be obtained after desabelianizing all the quantum states of $W$ according to the same total order $\preccurlyeq$ on the alphabet $\{1,\ldots,d\}$. This determination will be denoted by $\ord(W,\preccurlyeq)$. A determination that is not ordered is said \emph{unordered}.
\end{definition}

\begin{example}
In Example~\ref{ex:initial_ex_quantum}, the infinite words $w_1$ and $w_2$ are ordered determinations of $W$, respectively associated  with the total orders $1\preccurlyeq 2$ and $2\preccurlyeq' 1$ on the alphabet $\{1,2\}$. By contrast, $w_3$ and $w_4$ are not ordered determinations of $W$. Indeed, the letter $1$ precedes the letter $2$ in the desabelisanization of the first quantum state of $W$, while $2$ precedes $1$ in the second. 
\end{example}

\begin{remark}[\emph{Connection between quantum billiard words and the classical notion of generalized diagonals}] \label{rk:genralized_diagonal}
A generalized diagonal is a portion of a billiard trajectory joining two intersections of several faces, without containing itself an intersection of several faces. Such a finite trajectory is, within our framework, encoded by a portion of an infinite quantum billiard word, both preceded and followed by quantum states, but which does not contain a quantum state itself. It is well known that the words encoding generalized diagonals are \emph{bispecial}  (that is, they admit at least two distinct extensions to the left, and two distinct extension to the right in $\lan(\theta)$). When studying bispecial words, a central question is the determination of their ``extension graph'', which describes which left- and right-extensions are compatibles.  Lemma~\ref{lemmaII:langage_et_ordre} (which will be one of the three key lemmas of the paper)  yields sufficient conditions for left- and right-extensions of a word encoding a generalized diagonal to be compatibles, as well as sufficient conditions for them not to be.
\end{remark}


\subsubsection{Coincidence digraphs}

Let $U$ be a finite quantum billiard word. Let $x\in[0,1]^d$ and $\theta \in (\R_{>0})^d$ such that the infinite quantum billiard word $W(x,\theta)$ starts with $U$.  Denote by $t^1 \leq \ldots \leq t^m$ the impact times on the first $m$ faces hit by a ball launched with parameters $(x,\theta)$, where $m = \len(U)$---that is, the length of any of its determination.
Let $u$ be a determination of $U$.

\begin{definition}\label{def:digraph_coincidence}
The \emph{coincidence digraph} of $(x,\theta,U,u)$ is defined as follows.
\begin{itemize}
    \item[-] Its vertices are the letters $\{1,\ldots,d\}$.
    \item[-] There is an arrow from $i$ to $j$ labeled with $t \in \{t^1,\ldots,t^m\}$ if and only if a ball launched from $x$ with momentum $\theta$ hits both faces $i$ and $j$ at time $t$ and if, in the subword encoding this quantum state in the determination $u$ of $U$, the letter $i$ occurs before the letter $j$.
\end{itemize}
\end{definition}

\begin{example}[Continuing Examples~\ref{ex:initial_ex_quantum} and~\ref{ex:finite_quantum_words}] \label{ex:digraph_of_coincidences}
The coincidence digraph associated with the determination $u = 121212$ of the finite quantum billiard word $U = \overline{12} \; \overline{12} \; \overline{12}$ encoding the beginning of the trajectory of a ball launched from $(0,0)$ with momentum $(1,1)$ in the unit square consists of two vertices $1$ and $2$, which are connected by three arrows from $1$ to $2$, labeled with $1$, $2$ and $3$ respectively.

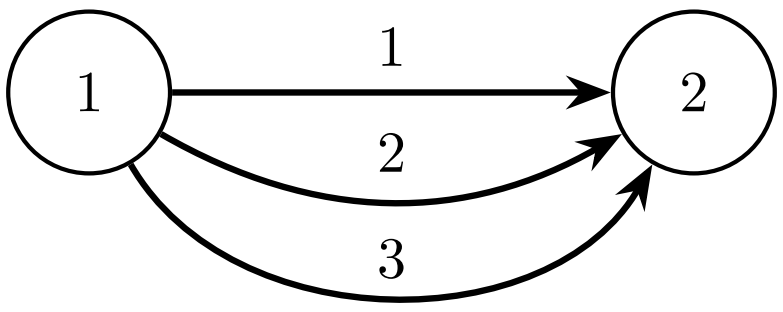
\begin{center}
\begin{tikzpicture}
\clip(-0.7,-1.5) rectangle (4.7,0.7);
\begin{scope}[every node/.style={circle,thick,draw, minimum size=1.07cm}]
    \node (A) at (0,0) {$1$};
    \node (B) at (4,0) {$2$};
\end{scope}

\begin{scope}[>={Stealth[black]},
              every edge/.style={draw=black,very thick}]
    \path [->] (A) edge (B);
    \path [->] (A) edge[bend right=30] (B);
    \path [->] (A) edge[bend right=60] (B);
\end{scope}

\draw (2,0.3) node {$1$};
\draw (2,-0.4) node {$2$};
\draw (2,-1.1) node {$3$};
\end{tikzpicture}
\end{center}
\end{example}

The following lemma introduces some basic properties of coincidence digraphs that will be needed in the sequel.

\begin{lemma}\label{lemma:basic_properties_digraph_coincidence}
Let $\G$ be the coincidence digraph of $(x,\theta,U,u)$.
\begin{enumerate}
        \item[\emph{1.}]
        \begin{enumerate}
            \item[\emph{(a)}] Every arrow of $\G$ connects two distinct vertices. 
            \item[\emph{(b)}] Let $i,j \in \{1,\ldots,d\}$. If $\G$ admits a directed path from $i$ to $j$, all of whose arrows have the same label $t$, then $\G$ admits an arrow from $i$ to $j$ labeled with $t$. 
            \item[\emph{(c)}] In every directed cycle of $\G$, there exist at least two arrows with distinct labels. (We recall that a \emph{directed cycle} is a nonempty directed path connecting a vertex to itself.)
        \end{enumerate}
      
    \item[\emph{2.}] Let $u' \in U$, and $\G'$ be the coincidence digraph of $(x,\theta,U,u')$. Then, if we ignore the directions of the arrows, the graphs $\G$ and $\G'$ coincide. 

    \item[\emph{3.}] The digraph $\G$ admits a directed cycle if and only if $u$ is an unordered determination of $U$. 
\end{enumerate}
\end{lemma}

\begin{proof}
For Assertion (1a), we proceed by contradiction. If there exists an arrow from $i$ to $i$ labeled with $t$, then by definition of $\G$, in the quantum state occurring at time $t$, a letter $i$ must occur strictly before another letter $i$. This is impossible, since it would mean that the ball hits at the same time the two parallel faces encoded by $i$.

\noindent For Assertion (1b), we recall that the existence of a directed path $(i_1,i_2,\ldots,i_\ell)$ whose arrows are all labeled with $t$ means that in the determination of the quantum state occurring at time $t$, the letter $i_1$ occurs before $i_2$, $i_2$ before $i_3$, $\ldots$, and $i_{\ell-1}$ before $i_\ell$. Therefore, $i_1$ occurs before $i_\ell$, which in turn induces the existence of an arrow from $i_1$ to $i_\ell$ labeled with $t$.

\noindent Assertion (1c) is an immediate consequence of (1a) and (1b): if there exists a directed path from a vertex $i$ to itself entirely labeled with $t$, then there exists also an arrow from $i$ to itself, which is impossible. 

\medskip

\noindent For Assertion (2), we recall that the set of vertices of both $\G$ and $\G'$ is $\{1,\ldots,d\}$, and there is an arrow from $i$ to $j$ or $j$ to $i$ labeled with $t$ if and only both faces $i$ and $j$ are hit at time $t$. Since this latter equivalence only depends on $(x,\theta)$, but not on the determination $u$ of $U$, we conclude that, up to the direction of the arrows, $\G$ and $\G'$ coincide.  

\medskip

\noindent For the direct implication of Assertion (3), let $(i_1,\ldots,i_\ell)$ be a directed cycle in $\G$. We proceed by contradiction and assume that there exist $\preccurlyeq$ a total order on $\{1,\ldots,d\}$ such that $u = \ord(U,\preccurlyeq)$. It is a consequence of Assertion (1a) that the cycle $(i_1,\ldots,i_\ell)$ contains at least two distinct vertices, say without loss of generality, $i_1 \neq i_\ell$. Then, the existence of a directed path from $i_1$ to $i_\ell$ implies, by transitivity of the order $\preccurlyeq$, the inequality $i_1 \preccurlyeq i_\ell$, while the existence of a directed path from $i_\ell$ to $i_1$ implies $i_\ell \preccurlyeq i_1$. A contradiction.

The converse implication of Assertion (3) follows from the following classical result: an acyclic directed graph always admits a \emph{topological sort} \cite[Section~22.4]{Corm09}.
 Specifically, if a digraph $\mathcal{H}$ has no directed cycle, then there exists a total order $\preccurlyeq$ on the vertices of $\mathcal{H}$ such that, if there exists a directed path from  $V_1$ to $V_2$ in $\mathcal{H}$, then $V_1 \preccurlyeq V_2$. 
Applying this theorem to the coincidence digraph $\G$, if $\G$ does not contain a directed cycle, then there exists a total order $\preccurlyeq$ on the alphabet $\{1,\ldots,d\}$ compatible with the direction of the arrows of $\G$. It then follows from the definition of $\G$ that $u=\ord(U,\preccurlyeq)$.

The proof of Lemma~\ref{lemma:basic_properties_digraph_coincidence} is complete.
\end{proof}


\subsection{Statement of the three key lemmas}

In this section, we state the three keys lemmas on which the proof of Proposition~\ref{prop:main} relies.

\begin{itemize}
    \item[-] The first lemma connects the rational dependence of the coordinate inverses of a momentum $\theta$ with the existence of a finite quantum word with direction $\theta$ admitting unordered determinations.

    \item[-] The second lemma claims that these unordered determinations never belong to the directional language $\lan(\theta)$.

    \item[-] The third lemma claims that at least one of these unordered determinations yet belongs to the directional languages $\lan(\theta')$, for some $\theta'$ that can be chosen arbitrarily close to $\theta$.
\end{itemize}
The proofs of these lemmas, which will be given at the end of the paper, rely on the study of coincidence digraphs.

\begin{lemma}\label{lemmaI:RDeffect}
Let $d \geq 1$ and $\theta \in (\R_{>0})^d$. The coordinate inverses of $\theta$ are rationally dependent if and only if there exists a finite quantum billiard word with direction $\theta$ that admits an unordered determination.
\end{lemma}


\begin{lemma}\label{lemmaII:langage_et_ordre}
Let $d \geq 1$ and $\theta \in (\R_{>0})^d$. Let $U$ be a finite quantum billiard word with direction $\theta$, and $u \in U$ one of its determination.
Then $u$ belongs to $\lan(\theta)$ if and only if $u$ is an ordered determination of $U$. 
\end{lemma}


\begin{lemma}\label{lemmaIII:Unordered_still_in_vicinity}
Let $d \geq 1$ and $\theta \in (\R_{>0})^d$. Let $U$ be a finite quantum billiard word with direction $\theta$. 
If $U$ admits an unordered determination, then, for every $\eps>0$, there exist $\theta' \in (\R_{>0})^d \cap \boul(\theta, \eps)$ and $u$ an unordered determination of $U$ such that $u \in \lan(\theta')$.
\end{lemma}


\begin{remark}
1) Lemma~\ref{lemmaIII:Unordered_still_in_vicinity} does not assert that for \emph{every} unordered determination $u \in U$, there exists $\theta' \in (\R_{>0})^d$ such that $u \in \lan(\theta')$. This latter assertion is false in general. Indeed, continuing Examples~\ref{ex:initial_ex_quantum} and~\ref{ex:finite_quantum_words}, for $d=2$, $\theta = (1,1)$, and $U = \overline{12} \; \overline{12} \; \overline{12}$, we have that $u = 122112$ is an unordered determination of $U$, and yet, there exists no $\theta' \in (\R_{>0})^2$ such that $u \in \lan(\theta')$. Indeed, $u$ is not \emph{balanced}, and thus, not the subword of a Sturmian word~\cite{MH40}. 

2) It follows from the finiteness of $\card(U)$ and the pigeonhole principle  that, in Lemma \ref{lemmaIII:Unordered_still_in_vicinity}, the determination $u$ can be chosen independently of $\eps$. (This will not be needed in the paper.)
\end{remark}

\subsection{Proof of Proposition~\ref{prop:main} from the three lemmas}

We temporarily admit Lemmas~\ref{lemmaI:RDeffect}, \ref{lemmaII:langage_et_ordre} and~\ref{lemmaIII:Unordered_still_in_vicinity}, and prove Proposition~\ref{prop:main}.

\begin{proof}[Proof of Proposition \ref{prop:main}] Let $d\geq 1$ and $\theta\in\R^d$ with nonzero coordinates. 
Assume that the inverses of the coordinates of $\theta$ are rationally dependent.
By Lemma~\ref{lemmaI:RDeffect} (we recall that, without loss of generality, we can assume that the coordinates of $\theta$ are positive), there exists a finite quantum billiard word $U$ with direction $\theta$ that admits an unordered determination. Denote by $n_0$ the \emph{length of $U$}, that is, the common length of any of its determinations.

First, by Lemma~\ref{lemmaIV:sort_of_continuity} applied to $\theta$ and $n_0$, there exists $\eps>0$ such that for every $\theta'\in \boul(\theta,\eps)$, we have
\begin{equation}\label{eq:proofPropC}
	\lan_{n_0}(\theta)\subseteq\lan_{n_0}(\theta'). 
\end{equation}

Furthermore, by Lemma~\ref{lemmaIII:Unordered_still_in_vicinity} applied to this $\eps$, there exists $\theta'\in \boul(\theta,\eps)$ and $u\in U$ an unordered determination of $U$ such that $u\in\lan_{n_0}(\theta')$. But since $u$ is an unordered determination of $U$, we also have $u\notin\lan(\theta)$ by Lemma~\ref{lemmaII:langage_et_ordre}. Therefore, the inclusion \eqref{eq:proofPropC} is strict.

The proof of Proposition~\ref{prop:main} is not complete yet, because $\theta'$ may not have rationally independent coordinates and rationally independent coordinate inverses.
But by Lemma~\ref{lemmaIV:sort_of_continuity} applied to the new momentum $\theta'$, there exists $\eps'>0$ such that, for every $\theta''\in \boul(\theta',\eps')$, we have $\lan_{n_0}(\theta')\subseteq\lan_{n_0}(\theta'')$. Finally, the nonempty open ball $\boul(\theta',\eps')$ contains  momenta $\theta''$ with rationally independent coordinates and rationally independent coordinate inverses, for which we thus have
\[
    \lan_{n_0}(\theta)\varsubsetneq\lan_{n_0}(\theta')\subseteq\lan_{n_0}(\theta'').
\]
The proof of Proposition~\ref{prop:main} is complete.
\end{proof}

%
%
\subsection{Proof of Lemma \ref{lemmaI:RDeffect}}

\paragraph{Proof of the direct implication.} Assume that the inverses of the coordinates of $\theta$ are rationally dependent, and let $n_1,\ldots,n_d \in \Z$, not all zero, such that 
\begin{equation}\label{eq:proof_lemmaI_CL}
    \sum\limits_{i=1}^d \frac{n_i}{\theta_i} = 0.  
\end{equation}

First, we define a starting position $x=(x_1,\ldots,x_d) \in [0,1]^d$ as follows. Set $I = \{i \in \{1,\ldots,d\} \text{ such that } n_i > 0\}$ and $J = \{j \in \{1,\ldots,d\} \text{ such that } n_j <0\}$. Clearly, $I$ and $J$ are nonempty, disjoint, and their union is a subset of $\{1,\ldots,d\}$. Denote by $p$ and $q$ the cardinals of $I$ and $J$ respectively, and by $i_1,\ldots,i_p$ and $j_1,\ldots,j_q$ their elements. We introduce two finite sequences $(t_k)_{0\leq k\leq p}$ and $(\tau_\ell)_{0\leq\ell\leq q}$ taking values in $\R_{>0}$ as follows: for every $k \in \{0,\ldots,p\}$,
\begin{equation}\label{eq:proofI_deftk}
    t_k = 1 + \sum\limits_{s=1}^k \frac{n_{i_s}}{\theta_{i_s}}, 
\end{equation}
and for every $\ell \in \{0,\ldots,q\}$,
\[
    \tau_\ell = 1 + \sum\limits_{s=1}^\ell \frac{-n_{j_s}}{\theta_{j_s}}. 
\]
Observe that:
\begin{enumerate}
    \item We have $t_0 = \tau_0 = 1$.
    \item Both sequences are increasing (since all $n_{i_k}>0$ and all $n_{j_{\ell}}<0$).
    \item Due to Equality~\eqref{eq:proof_lemmaI_CL}, we have $t_p = \tau_q$.
\end{enumerate}

\noindent Now, for every $k \in \{1,\ldots,p\}$ and $\ell \in \{1,\ldots,q\}$, we set:
\begin{equation}\label{eq:proofI_defx}
    \begin{cases}
        x_{i_k} = \big\lceil t_{k-1}\theta_{i_k}\big\rceil - t_{k-1}\theta_{i_k},\\
        \\
        x_{j_\ell} = \big\lceil \tau_{\ell-1}\theta_{j_\ell} \big\rceil - \tau_{\ell-1}\theta_{j_\ell}.
    \end{cases}
\end{equation}
The coordinates of $x$ whose index is not in $I\cup J$ are of no importance; we set them to zero.

\begin{lemma}\label{lemma:proof_lemmaI_DoublesHits}
With such an initial position $x$ in the cube, a ball launched with momentum $\theta$ will hit at least two faces simultaneously at each time $t \in \{t_0,\ldots,t_p\}\cup\{\tau_0,\ldots,\tau_q\}$. More precisely:

\begin{enumerate} 
    \item At time $t_0=\tau_0$, the ball hits both faces $i_1$ and $j_1$.
    \item At time $t_p=\tau_q$, the ball hits both faces $i_p$ and $j_q$.
    \item For every $k \in \{1,\ldots,p-1\}$, the ball hits both faces $i_k$ and $i_{k+1}$ at time $t_k$.
    \item For every $\ell \in \{1,\ldots,q-1\}$, the ball hits both faces $j_\ell$ and $j_{\ell+1}$ at time $\tau_\ell$.
\end{enumerate}
\end{lemma}

\begin{proof}[Proof of Lemma \ref{lemma:proof_lemmaI_DoublesHits}]
First, we claim that that for every $k \in \{1,\ldots,p\}$, the ball hits a face encoded by $i_k$ at both time $t_{k-1}$ and $t_k$.
Indeed, a quick calculus shows that for every such $k$, both $x_{i_k} + t_{k-1} \theta_{i_k}$ and $x_{i_k} + t_k \theta_{i_k}$ are integers:
\begin{equation}\label{eq:proofI_sublemma}
    x_{i_k} + t_{k-1} \theta_{i_k} = \big\lceil t_{k-1}\theta_{i_k}\big\rceil - t_{k-1}\theta_{i_k} + t_{k-1} \theta_{i_k} = \big\lceil t_{k-1}\theta_{i_k}\big\rceil,
\end{equation}
where the first equality comes from~\eqref{eq:proofI_defx}; and
\[
    x_{i_k} + t_k \theta_{i_k} = x_{i_k} + \Big(t_{k-1} + \frac{n_{i_k}}{\theta_{i_k}}\Big)\theta_{i_k} = \big\lceil t_{k-1}\theta_{i_k}\big\rceil + n_{i_k},
\]
where the first equality comes from~\eqref{eq:proofI_deftk}, and the second from~\eqref{eq:proofI_sublemma}.
With a similar argument, we have that for every $\ell \in \{1,\ldots,q\}$ the ball hits a face encoded by $j_\ell$ at both time $\tau_{\ell-1}$ and $\tau_\ell$.
 The four assertions of Lemma~\ref{lemma:proof_lemmaI_DoublesHits} follow.
\end{proof}

Now, denote by $U$ the quantum billiard word encoding the trajectory of a ball launched from $x$ with momentum $\theta$ during the time interval $(0, t_p=\tau_q]$. This finite quantum billiard word will contain (at least) $\card \{t_0,\ldots,t_p,\tau_0,\ldots,\tau_q\}$ quantum states, coming from the impacts described in Lemma~\ref{lemma:proof_lemmaI_DoublesHits}.

\begin{remark}
1) We have 
$\card \{t_0,\ldots,t_p,\tau_0,\ldots,\tau_q\} \leq p+1 + q+1 - 2 = p+q \leq d.$ (Note that the first inequality is not necessarily an equality since we may have $t_k = \tau_\ell$ for some $(k,l) \in \{1,\ldots,p-1\}\times\{1,\ldots,q-1\}$.)

2) It is not excluded that $U$ has other quantum states at times not in $\{t_0,\ldots,t_p,\tau_0,...,\tau_q\}$; and it is not excluded either that at a time $t \in \{t_0,\ldots,t_p,\tau_0,\ldots,\tau_q\}$, the ball additionally hits faces not described in Lemma~\ref{lemma:proof_lemmaI_DoublesHits}. 
However, this will not be of importance in the sequel.
\end{remark}

\noindent We now construct a determination $u \in U$ such that
\begin{itemize}
    \item[-] for every $k \in \{1,\ldots,p-1\}$, the letter $i_k$ appears before $i_{k+1}$ in the determination of the quantum state encoding the impact at time $t_k$;
    \item[-] for every $\ell \in \{1,\ldots,q-1\}$, the letter $j_{\ell+1}$ appears before $j_\ell$ in the determination of the quantum state encoding the impact at time $\tau_\ell$;
    \item[-] the letter $j_1$ appears before the letter $i_1$ in the determination of the quantum state encoding the impact at time $t_0=\tau_0$;
    \item[-] the letter $i_p$ appears before the letter $j_q$ in the determination of the quantum state encoding the impact at time $t_p=\tau_q$.
\end{itemize}

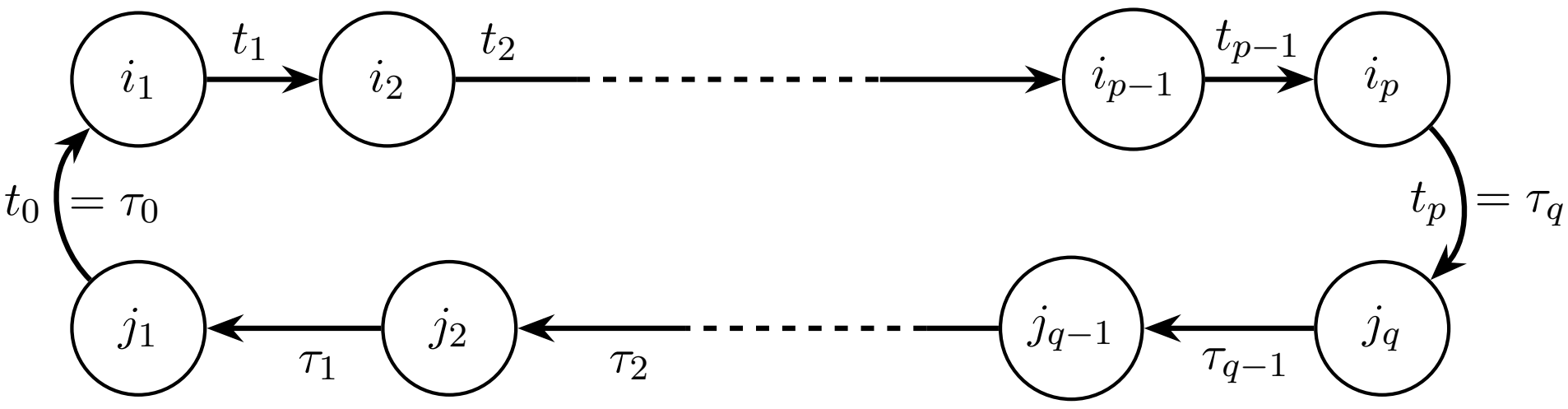
\begin{figure}[!h]
\begin{center}
\begin{tikzpicture}
\clip(-1.2,-2.6) rectangle (11.6,0.7);
\begin{scope}[every node/.style={circle,thick,draw, minimum size=1.07cm}]
    \node (A) at (0,0) {$i_1$};
    \node (B) at (2,0) {$i_2$};
    \node (D) at (8,0) {$i_{p-1}$};
    \node (E) at (10,0) {$i_{p}$};

    \node (F) at (10,-2) {$j_q$};
    \node (G) at (7.5,-2) {$j_{q-1}$};
    \node (I) at (2.5,-2) {$j_2$};
    \node (J) at (0,-2) {$j_1$};
\end{scope}

\begin{scope}[>={Stealth[black]},
              every edge/.style={draw=black,very thick}]
    \path [->] (A) edge (B);
    \path (B) -- (D) coordinate[pos=0.2] (M1) coordinate[pos=0.7] (M2);
        \draw[very thick] (B) -- (M1);
        \draw[very thick,dashed] (M1) -- (M2);
        \draw[very thick,->] (M2) -- (D);
    \path [->] (D) edge (E);
    \path [->] (E) edge[bend right=-45] (F);
    \path [->] (F) edge (G);
    \path (G) -- (I) coordinate[pos=0.15] (M1) coordinate[pos=0.65] (M2);
        \draw[very thick] (G) -- (M1);
        \draw[very thick,dashed] (M1) -- (M2);
        \draw[very thick,->] (M2) -- (I);
    \path [->] (I) edge (J);
    \path [->] (J) edge[bend right=-45] (A);
    
\end{scope}

\draw (0.9,0.3) node {$t_1$};
\draw (2.9,0.3) node {$t_2$};
\draw (9,0.3) node {$t_{p-1}$};
\draw (10.85,-1) node {$t_p\;=\tau_q$};

\draw (1.45,-2.3) node {$\tau_1$};
\draw (3.95,-2.3) node {$\tau_2$};
\draw (8.9,-2.3) node {$\tau_{q-1}$};
\draw (-0.45,-1) node {$t_0\;=\tau_0$};

\end{tikzpicture}
\caption{\label{Fig:proof_lemmaI_direct} A portion of the coincidence digraph of $(x,\theta,U,u)$ in the proof of the direct implication of Lemma~\ref{lemmaI:RDeffect}.} 
\end{center}
\end{figure}

\noindent The coincidence digraph of $(x,\theta,U,u)$ thus contains the directed cycle \[(i_1,i_2,\ldots,i_{p-1},i_p,j_q,j_{q-1},\ldots,j_2,j_1)\] (see Figure~\ref{Fig:proof_lemmaI_direct}).
By Lemma~\ref{lemma:basic_properties_digraph_coincidence}, Assertion~3, we conclude that $u$ is not an ordered determination of $U$. The direct implication of Lemma~\ref{lemmaI:RDeffect} is proven.


\paragraph{Proof of the converse implication in Lemma~\ref{lemmaI:RDeffect}.}
Let $\theta=(\theta_1,\ldots,\theta_d) \in (\R_{>0})^d$. Let $U$ be a finite quantum billiard word with direction $\theta$, and assume that $U$ admits an unordered determination $u$.

\begin{figure}[!h]
\begin{center}
\begin{tikzpicture}
\clip(-0.6,-1.4) rectangle (10.6,0.7);
\begin{scope}[every node/.style={circle,thick,draw, minimum size=1.07cm}]
    \node (A) at (0,0) {$i_1$};
    \node (B) at (2,0) {$i_2$};
    \node (C) at (4,0) {$i_3$};
    \node (D) at (8,0) {$i_{\ell-1}$};
    \node (E) at (10,0) {$i_{\ell}$};
\end{scope}

\begin{scope}[>={Stealth[black]},
              every edge/.style={draw=black,very thick}]
    \path [->] (A) edge (B);
    \path [->] (B) edge (C);
    \path (C) -- (D) coordinate[pos=0.2] (M1) coordinate[pos=0.7] (M2);
        \draw[very thick] (C) -- (M1);
        \draw[very thick,dashed] (M1) -- (M2);
        \draw[very thick,->] (M2) -- (D);
    \path [->] (D) edge (E);
    \path [->] (E) edge[bend right=-25] (A);
\end{scope}

\draw (0.9,0.3) node {$t_1$};
\draw (2.9,0.3) node {$t_2$};
\draw (9,0.3) node {$t_{\ell-1}$};
\draw (5,-1.1) node {$t_\ell$};
\end{tikzpicture}
\caption{\label{Fig:proof_lemmaI_converse} The cycle in the coincidence digraph of $(x,\theta,U,u)$, in the proof of the converse implication of Lemma~\ref{lemmaI:RDeffect}.} 
\end{center}
\end{figure}
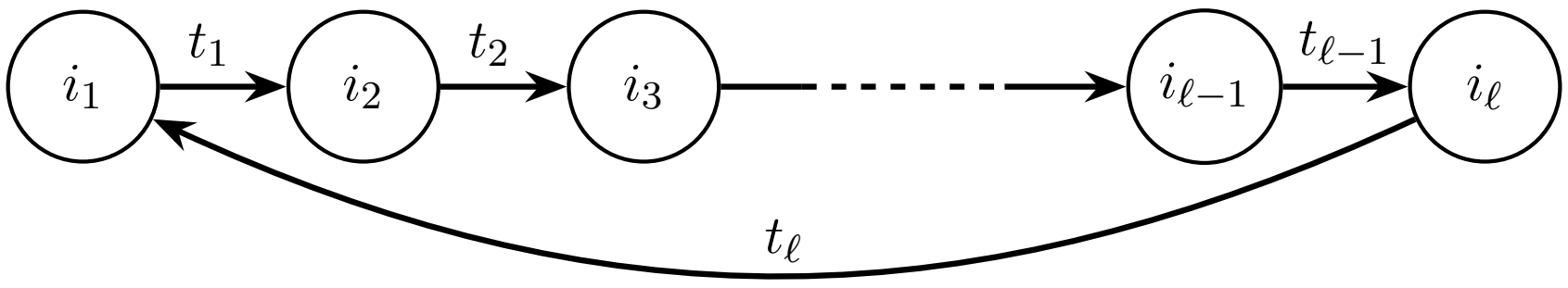

Denote by $x \in [0,1]^d$ a starting position such that the infinite quantum billiard word $W(x,\theta)$ starts with $U$, and by $\G$ the 
 coincidence digraph of $(x,\theta,U,u)$. By Lemma~\ref{lemma:basic_properties_digraph_coincidence}, Assertion~3, since $u$ is not an ordered determination of $U$, $\G$ admits a directed cycle. Up to shortening this cycle, we assume that it does not visit a same vertex twice. Let $\ell$ be the length of the cycle (we already know that $\ell\geq 2$ by Lemma~\ref{lemma:basic_properties_digraph_coincidence}, Assertion 1a), and denote by $i_1,\ldots,i_\ell$ its successive vertices, and by $t_1,\ldots,t_\ell$ the labels of its successive arrows, following the convention of Figure~\ref{Fig:proof_lemmaI_converse}.


It follows from the definition of $\G$ that for every $k \in \{1,\ldots,\ell\}$, the face $i_k$ is hit at both time $t_{k-1}$ and $t_k$ (where $t_0$ is cyclically identified with $t_\ell$). Therefore, by Equation~\eqref{eq:impact_formula}, for every $k \in \{1,\ldots,\ell\}$, there exists $n_k \in \Z$ such that 
\begin{equation}\label{eq:proofI_conv_small_contributions}
    t_k-t_{k-1} = \frac{n_k}{\theta_{i_k}}.  
\end{equation}
Summing these contributions along the cycle, we obtain
\[
    \sum\limits_{k=1}^\ell  \frac{n_k}{\theta_{i_k}} = \sum\limits_{k=1}^\ell \big(t_k - t_{k-1}\big) = t_\ell - t_0 = 0.
\]
Furthermore, by Lemma~\ref{lemma:basic_properties_digraph_coincidence}, Assertion~1c, there exists at least one $k \in \{1,\ldots,\ell\}$ such that $t_{k-1} \neq t_k$, from which we deduce by Equation~\eqref{eq:proofI_conv_small_contributions} that at least one $n_k$ is nonzero.
Therefore, the family  $\{1/\theta_{i_k}, \; 1\leq k\leq \ell\}$ is rationally dependent; and so is the super family $\{1/\theta_1,\ldots,1/\theta_d\}$.

The proof of Lemma~\ref{lemmaI:RDeffect} is complete.

%
%
\subsection{Proof of Lemma~\ref{lemmaII:langage_et_ordre}}

\paragraph{Proof of the direct implication.} 
Let $U$ be a finite quantum billiard word with direction $\theta=(\theta_1,\ldots,\theta_d)$ and $u \in U$ be one of its determination. Assume that $u \in \lan(\theta)$. We proceed by contradiction, and also assume  that $u$ is not an ordered determination of $U$.

Let $x\in(0,1)^d$ such that the quantum billiard word $W(x, \theta)$ starts with $U$. Let $y \in \init(\theta)\cap(0,1)^d$ such that the regular billiard word $w(y,\theta)$ also starts with $u$.

We are going to simultaneously construct two digraphs: the coincidence digraph $\G_x$ of $(x,\theta,U,u)$ and a ``companion'' digraph $\G_y$. These digraphs will have the same set of vertices and arrows, but their arrow labels will differ. 
More precisely, there is an arrow from $i$ to $j$ in $\G_x$ (labeled with $t \in \R_{>0}$) and in $\G_y$ (currently unlabeled) if and only if a ball launched from $x$ with momentum $\theta$ hits both faces $i$ and $j$ at time $t$ (or, equivalently, if there exist $m_i,m_j \in \N$ such that $x_i+t\theta_i = m_i$ and $x_j + t\theta_j = m_j$ by~\eqref{eq:impact_formula}) and if, in the subword encoding this quantum state in $u$, the letter $i$ occurs before the letter $j$. 
In the graph $\G_y$, this arrow will be labeled with the pair $(\tau, \tau')$, which are the times at which the faces $i$ and $j$ are hit for the $m_i$-th and $m_j$-th times respectively, by a ball launched from $y$ with momentum $\theta$. (In other words, $y_i+\tau\theta_i = m_i$ and $y_j + \tau' \theta_j = m_j$.)  Note that since $y \in \init(\theta)$, and since the $m_i$-th occurrence of $i$ precedes the $m_j$-th occurrence of $j$ in $u$, we always have 
\begin{equation}\label{eq:proofII_direct_taudelay}
    \tau' - \tau > 0. 
\end{equation}

\begin{example}[Continuing Example \ref{ex:digraph_of_coincidences}]
Let $d=2$, $\theta=(1,1)$, $x = (0,0)$, $U=\overline{12} \; \overline{12} \; \overline{12}$ and $u = 121212$. Set $y=(0.5,0)$. Observe that $y \in \init(\theta)$, and that the regular billiard word $w(y,\theta)$ starts with $u$. 

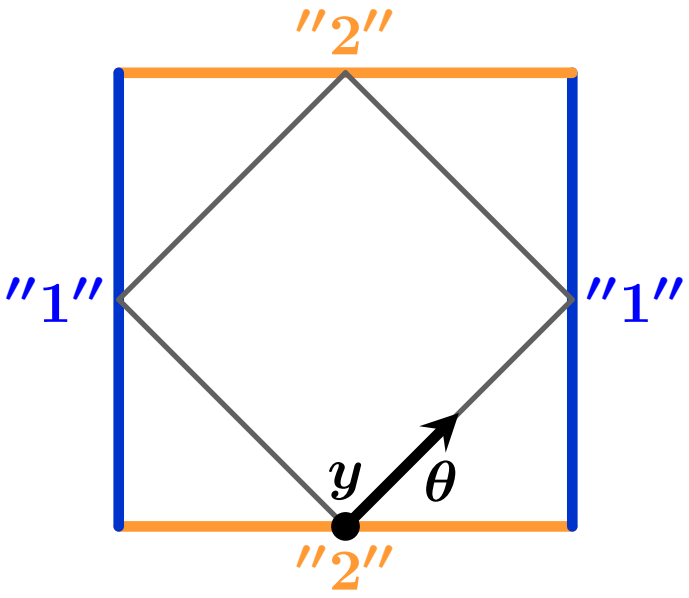
\begin{center}
\begin{tikzpicture}[line cap=round,line join=round,>=stealth,x=3cm,y=3cm]
\clip(-.26,-.15) rectangle (1.26,1.15);
\draw [line width=2pt, color=orange] (0,0)-- (1,0);
\draw [line width=2pt, color=bleu] (1,0)-- (1,1);
\draw [line width=2pt, color=orange] (1,1)-- (0,1);
\draw [line width=2pt, color=bleu] (0,1)-- (0,0);

\draw [line width=1pt,color=gris] (1,0.5)-- (0.5,1);
\draw [line width=1pt,color=gris] (0.5,1)-- (0,0.5);
\draw [line width=1pt,color=gris] (0,0.5)-- (0.5,0);
\draw [line width=1pt,color=gris] (0.5,0)-- (1,0.5);

\draw [->,line width=2pt] (0.5,0) -- (0.75,0.25);
\draw [fill=black] (0.5,0) circle (2.5pt);
\draw (0.5,0.1) node {$\large\bm{y}$};
\draw (0.71,0.10) node {$\large\bm{\theta}$};
\draw (-0.14,0.5) node {\textcolor{blue}{$\bm{''1''}$}};
\draw (1.14,0.5) node {\textcolor{blue}{$\bm{''1''}$}};
\draw (0.5,-0.09) node {\textcolor{orange}{$\bm{''2''}$}};
\draw (0.5,1.09) node {\textcolor{orange}{$\bm{''2''}$}};
\end{tikzpicture}
\end{center}

\noindent The coincidence digraph $\G_x$ was given in Example~\ref{ex:digraph_of_coincidences}. Its companion digraph $\G_y$ is:


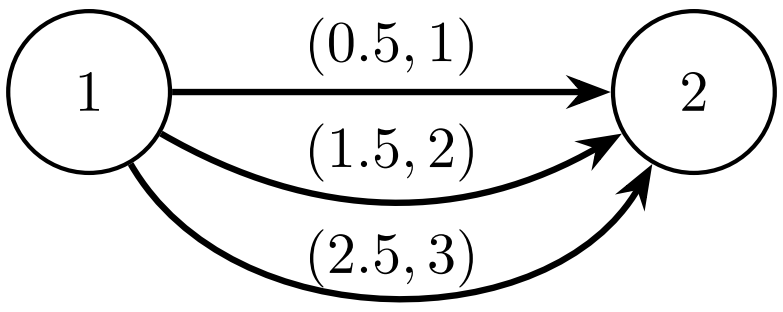
\begin{center}
\begin{tikzpicture}
\clip(-0.7,-1.5) rectangle (4.7,0.7);
\begin{scope}[every node/.style={circle,thick,draw, minimum size=1.07cm}]
    \node (A) at (0,0) {$1$};
    \node (B) at (4,0) {$2$};
\end{scope}

\begin{scope}[>={Stealth[black]},
              every edge/.style={draw=black,very thick}]
    \path [->] (A) edge (B);
    \path [->] (A) edge[bend right=30] (B);
    \path [->] (A) edge[bend right=60] (B);
\end{scope}

\draw (2,0.3) node {$(0.5,1)$};
\draw (2,-0.4) node {$(1.5,2)$};
\draw (2,-1.1) node {$(2.5,3)$};
\end{tikzpicture}
\end{center}


\end{example}

Coming back to the proof of Lemma~\ref{lemmaII:langage_et_ordre}, since $\G_x$ is the coincidence digraph of $(x,\theta,U,u)$, and since $u$ is an unordered determination of $U$,  it follows from Lemma~\ref{lemma:basic_properties_digraph_coincidence}, Assertion~$3$ that $\G_x$ contains a cycle. Let $(i_1,\ldots,i_\ell)$ be such a cycle, whose arrows are still labeled with  $(t_1,\ldots,t_{\ell})$ following the convention of Figure~\ref{Fig:proof_lemmaI_converse}. 

\begin{figure}[!h]
\begin{center}
\begin{tikzpicture}
\clip(-0.6,-1.6) rectangle (11.6,0.7);
\begin{scope}[every node/.style={circle,thick,draw, minimum size=1.07cm}]
    \node (A) at (0,0) {$i_1$};
    \node (B) at (2.5,0) {$i_2$};
    \node (C) at (5,0) {$i_3$};
    \node (D) at (8,0) {$i_{\ell-1}$};
    \node (E) at (11,0) {$i_{\ell}$};
\end{scope}

\begin{scope}[>={Stealth[black]},
              every edge/.style={draw=black,very thick}]
    \path [->] (A) edge (B);
    \path [->] (B) edge (C);
    \path (C) -- (D) coordinate[pos=0.2] (M1) coordinate[pos=0.7] (M2);
        \draw[very thick] (C) -- (M1);
        \draw[very thick,dashed] (M1) -- (M2);
        \draw[very thick,->] (M2) -- (D);
    \path [->] (D) edge (E);
    \path [->] (E) edge[bend right=-25] (A);
\end{scope}

\draw (1.15,0.3) node {$(\tau_1,\tau'_1)$};
\draw (3.65,0.3) node {$(\tau_2,\tau'_2)$};
\draw (9.45,0.3) node {$(\tau_{\ell-1},\tau'_{\ell-1})$};
\draw (5.5,-1.15) node {$(\tau_\ell,\tau'_\ell)$};
\end{tikzpicture}
\caption{\label{Fig:proofII_companion_digraph} The cycle in the companion digraph $\G_y$, in the proof of the direct implication of Lemma~\ref{lemmaII:langage_et_ordre}.} 
\end{center}
\end{figure}
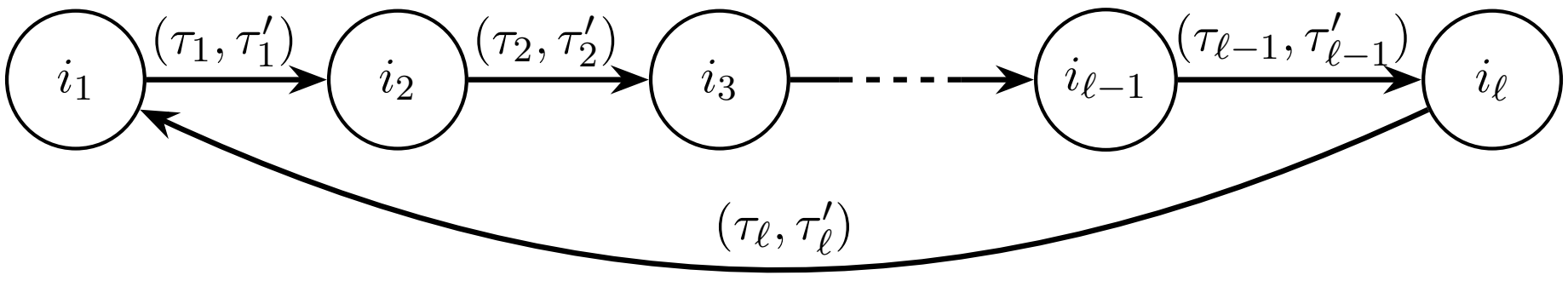

Denote by $(\tau_1,\tau'_1), \ldots, (\tau_\ell,\tau_\ell')$ the labels of the \emph{same} cycle in $\G_y$ (see Figure \ref{Fig:proofII_companion_digraph}).
It follows from the definitions of $\G_x$ and $\G_y$ that for every $k \in \{1,\ldots,\ell\}$:
\begin{enumerate}
    \item A ball launched from $x$ hits the face $i_k$ at both time $t_{k-1}$ and $t_k$, say for the $m_{i_k}$ and $n_{i_k}$ times respectively; hence $\theta_{i_k} (t_k-t_{k-1}) = n_{i_k} - m_{i_k}$. (Here and hereafter, we cyclically identify the indices $0$ and $\ell$.)

    \item A ball launched from $y$ hits the face $i_k$ for the $m_{i_k}$-th time at time $\tau'_{k-1}$ and for the $n_{i_k}$-th time at time $\tau_k$; hence $\theta_{i_k} (\tau_k-\tau'_{k-1})= n_{i_k} - m_{i_k}$.
\end{enumerate}

Thus, since $\theta_{i_k} \neq 0$, for every $k \in \{1,\ldots,\ell\}$, we have 
\begin{equation}\label{eq:proofII_direct_tau_t}
    \tau_k-\tau'_{k-1} = t_k-t_{k-1}.
\end{equation}
 Therefore, summing along the cycle in $\G_y$ (we naturally continue to identify the indices $0$ and $\ell$), we have
\[
    \begin{array}{rcl}
        0 &=& \ds \sum\limits_{k=1}^\ell \big(\tau_k - \tau_{k-1}\big)\\
        \\
        &=& \ds \sum\limits_{k=1}^\ell \big(\tau_k - \tau'_{k-1} + \tau'_{k-1} - \tau_{k-1}\big)\\
        \\
        &\underset{\eqref{eq:proofII_direct_tau_t}}{=}& \ds \sum\limits_{k=1}^\ell \big(t_k - t_{k-1}\big) \;\;+\;\; \sum\limits_{k=1}^\ell \big(\tau'_{k-1} - \tau_{k-1}\big)\\
        \\
        &=& \ds 0 \;\;+\;\; \sum\limits_{k=1}^\ell \big(\tau'_{k-1} - \tau_{k-1}\big).
    \end{array}
\]
But this latter quantity is positive by Equation~\eqref{eq:proofII_direct_taudelay}. A contradiction. This concludes the proof of the direct implication of Lemma~\ref{lemmaII:langage_et_ordre}.


\paragraph{Proof of the converse implication in Lemma \ref{lemmaII:langage_et_ordre}.} 

Let $U$ be a finite quantum billiard word with direction $\theta$, and $u$ an ordered determination of $U$. Denote by $x=(x_1,\ldots,x_d) \in (0,1)^d$ a starting position such that the infinite quantum billiard word $W(x,\theta)$ starts with $U$, and by $\preccurlyeq$ a total order on the alphabet $\{1,\ldots,d\}$ such that $u = \ord(U,\preccurlyeq)$. We want to prove that $u \in \lan(\theta)$.

Denote by $m = \len(u)$, and by $t^1 \leq \ldots \leq t^m$ the times at which a ball launched from $x$ with momentum $\theta$ hits its first $m$ faces (which are thus encoded by the letters of $u$). Denote also by $t^{m+1}$ the time of the first impact not encoded by $u$. Since a finite quantum billiard word does not cut quantum states, we have the strict inequality $t^m<t^{m+1}$.

Let $\delta t$ be the smallest duration between two asynchronous impacts: 
\[
    \delta t = \min \big\{t^{k+1}-t^k, \text{ $1\leq k\leq m$ and $t^{k+1}\neq t^k$} \big\}. 
\]
Since $t^m<t^{m+1}$, the set above is non-empty, whence $\delta t \in \R_{>0}$.

Let $y = (y_1,\ldots,y_d) \in \init(\theta)$ such that
\begin{enumerate}
    \item[(C1)] $(x_i-y_i)/\theta_i \in (0,\delta t/2)$ for all $i \in \{1,\ldots,d\}$;
    \item[(C2)] these quantities are ordered following $\preccurlyeq$. More precisely, for every $i, j \in \{1,\ldots,d\}$, we have
    \[
        \frac{x_i-y_i}{\theta_i} < \frac{x_j-y_j}{\theta_j} \quad \Longleftrightarrow \quad i\prec j.
    \]
\end{enumerate}

We claim that such a position $y \in \init(\theta)$ exists, and that the regular billiard word $w(y,\theta)$ starts with $u$.

\begin{lemma}\label{lemma:sublemma_proofII_converse_yexists} 
There exists $y \in \init(\theta)$ satisfying (C1) and (C2).
\end{lemma}

\begin{proof}
Denote by $j_1,\ldots,j_d$ the letters $1,\ldots,d$ ordered with respect to $\preccurlyeq$:
\[
    j_1 \prec j_2 \prec \ldots \prec j_d.
\]
\noindent We construct step by step the coordinates of $y$, from $y_{j_d}$ to $y_{j_1}$.
First, we choose $y_{j_d}$ in the open interval
\[
    \left(\max\Big(0,x_{j_d} - \frac{\delta t}{2} \theta_{j_d}\Big) \; , \; x_{j_d}\right).
\]
This interval is nonempty since $x_{j_d}>0$ and $\frac{\delta t}{2}  \theta_{j_d}> 0$. Then, for every $k \in \{1,\ldots,d-1\}$, we choose $y_{j_k}$ in the open interval
\[
    \left(\max\Big(0,x_{j_k} - \frac{(x_{j_{k+1}}-y_{j_{k+1}})\theta_{j_k}}{\theta_{j_{k+1}}}\Big) \; , \; x_{j_k}\right).
\]
This interval is nonempty since $x_{j_k}>0$ and $(x_{j_{k+1}}-y_{j_{k+1}})\theta_{j_k}/\theta_{j_{k+1}}>0$.

With such choices, the coordinate $y_{j_d}$ clearly satisfies Condition~(C1), and for every $k \in \{1,\ldots,d-1\}$, we have:
\[
    0 \;<\; \frac{x_{j_k} - y_{j_k}}{\theta_{j_k}} \;<\; \frac{x_{j_{k+1}} - y_{j_{k+1}}}{\theta_{j_{k+1}}}.
\]
It follows that the starting position $y$ thus constructed satisfies both conditions (C1) and (C2). 

Finally, since the coordinates of $y$ were chosen in nonempty open intervals, there exists an open neighborhood of $y$ in which~(C1) and~(C2) are still satisfied. Since $\init(\theta)$ is dense in $[0,1]^d$, we conclude that there exists $y' \in \init(\theta)$ satisfying~(C1) and~(C2). The proof of Lemma~\ref{lemma:sublemma_proofII_converse_yexists} is complete.
\end{proof}

\begin{lemma} \label{lemma:sublemma_proofII_converse_startswithu}
The regular billiard word $w(y,\theta)$ starts with $u$.
\end{lemma}

\begin{proof}
A quick calculus (already done for Equation~\eqref{eq:impact_formula}) shows that  if a ball launched with parameters $(x,\theta)$ hits a face $i$ for the $k$-th time at time $t \in \R_{>0}$, then a ball launched with parameters $(y,\theta)$ will hit the face $i$ for the $k$-th time at time
\[
    \tau = t + \frac{x_i-y_i}{\theta_i}.
\]
Therefore, since the delay $(x_i-y_i)/\theta_i$ lies in the interval $(0,\delta t/2)$ by~(C1), and since the quantities $(x_i-y_i)/\theta_i$, for $i \in \{1,\ldots,d\}$, are ordered following $\preccurlyeq$ by (C2), the following assertions are true.
\begin{enumerate}
    \item During the time interval $(0, t^{m+1})$, a ball launched with parameters $(x,\theta)$ and a ball launched with parameters $(y, \theta)$ hit the same multiset of faces (a \emph{multiset} is a set in which the elements appear with multiplicity).

    \item Among these impacts, if a face $i$ was hit for the $k$-th time strictly before a face $j$ was hit for the $l$-th time by a ball launched from $(x,\theta)$,  then the $k$-th impact on $i$ and the $l$-th impact on $j$ occur in the same strict order when launching a ball with parameters $(y,\theta)$.

    \item If two faces $i$ and $j$ were hit simultaneously by the ball launched from $(x,\theta)$,  then they are hit in the order described by $\preccurlyeq$ by the ball launched with parameters $(y,\theta)$.
\end{enumerate}

Therefore, the first $m$ faces hit by the ball launched with initial parameters $(y,\theta)$ are encoded by $u$. 
\end{proof}

Therefore, we have $u \in \lan(w(y,\theta))$, hence $u \in \lan(\theta)$ as desired. The proof of Lemma~\ref{lemmaII:langage_et_ordre} is complete.


%
%
\subsection{Proof of Lemma~\ref{lemmaIII:Unordered_still_in_vicinity}}

Let $d \geq 1$, $\theta=(\theta_1,\ldots,\theta_d) \in (\R_{>0})^d$, and $U$ be a finite quantum word with direction $\theta$. Denote by $m$ the length of $U$, that is, the length of any of its determination. Assume that $U$ admits an unordered determination $u_1$. Let $\eps>0$.

\noindent
The proof of Lemma~\ref{lemmaIII:Unordered_still_in_vicinity} is structured as follows:
\begin{enumerate}
    \item Notational preamble.
    \item Construction of an ordered determination $u_2 \in U$ that shares some properties with $u_1$.
    \item Construction of  a momentum $\theta' \in (\R_{>0})^d \cap \boul(\theta,\eps)$ such that $x \in \init(\theta')$, and such that the first $m$  faces impacted by a ball launched with parameters $(x,\theta')$ are encoded by $u_2$.
    \item Construction of a starting position $x' \in \init(\theta')$ such that the first $m$  faces impacted by a ball launched with parameters $(x',\theta')$ are encoded by  a word $u_3$ sharing specific properties with $u_2$ and $u_1$.
    \item Final step: proof that $u_3$ is the word we were looking for, that is, that $u_3$ is an unordered determination of $U$ that belongs to $\lan(\theta')$. 
\end{enumerate}


\paragraph{Step 1/5: Preamble.} Denote by $x \in (0,1)^d$ a starting position such that the infinite quantum billiard word $W(x,\theta)$ starts with $U$. Let $\G_1$ be the coincidence digraph of $(x, \theta, U, u_1)$. By Lemma~\ref{lemma:basic_properties_digraph_coincidence}, Assertion~3, since $u_1$ is not an ordered determination of $U$, the coincidence digraph $\G_1$ admits a directed cycle $\Ccal_1$, that we can always reduce so that every vertex appears at most once ($\star$). Denote by $\ell$ its length, by $i_1,\ldots,i_\ell$ its successive vertices, by $e_1,\ldots,e_\ell$ its successive edges, and by $t_1,\ldots,t_\ell$ their respective labels. (The cycle $\Ccal_1$ is thus similar to that of Figure~\ref{Fig:proof_lemmaI_converse}.)

Furthermore, since such a cycle contains at least two distinct labels by Lemma~\ref{lemma:basic_properties_digraph_coincidence}, Assertion~1c, up to re-indexing the cycle, we assume that
\begin{equation}\label{eq:proofIII-refmin}
    t_\ell < t_1.
\end{equation}

\begin{figure}[!h]
\begin{center}
\begin{tikzpicture}
\clip(-0.6,-1.4) rectangle (10.6,0.7);
\begin{scope}[every node/.style={circle,thick,draw, minimum size=1.07cm}]
    \node (A) at (0,0) {$i_1$};
    \node (B) at (2,0) {$i_2$};
    \node (C) at (4,0) {$i_3$};
    \node (D) at (8,0) {$i_{\ell-1}$};
    \node (E) at (10,0) {$i_{\ell}$};
\end{scope}

\begin{scope}[>={Stealth[black]},
              every edge/.style={draw=black,very thick}]
    \path [->] (A) edge (B);
    \path [->] (B) edge (C);
    \path (C) -- (D) coordinate[pos=0.2] (M1) coordinate[pos=0.7] (M2);
        \draw[very thick] (C) -- (M1);
        \draw[very thick,dashed] (M1) -- (M2);
        \draw[very thick,->] (M2) -- (D);
    \path [->] (D) edge (E);
    \path [->] (A) edge[bend right=25] (E);
\end{scope}

\draw (0.9,0.3) node {$t_1$};
\draw (2.9,0.3) node {$t_2$};
\draw (9,0.3) node {$t_{\ell-1}$};
\draw (5,-1.1) node {$t_\ell$};
\end{tikzpicture}
\caption{\label{Fig:proofIII_G2} The cyclic portion of the coincidence digraph $\G_2$ in the proof of Lemma~\ref{lemmaIII:Unordered_still_in_vicinity}.}
\end{center}
\end{figure}
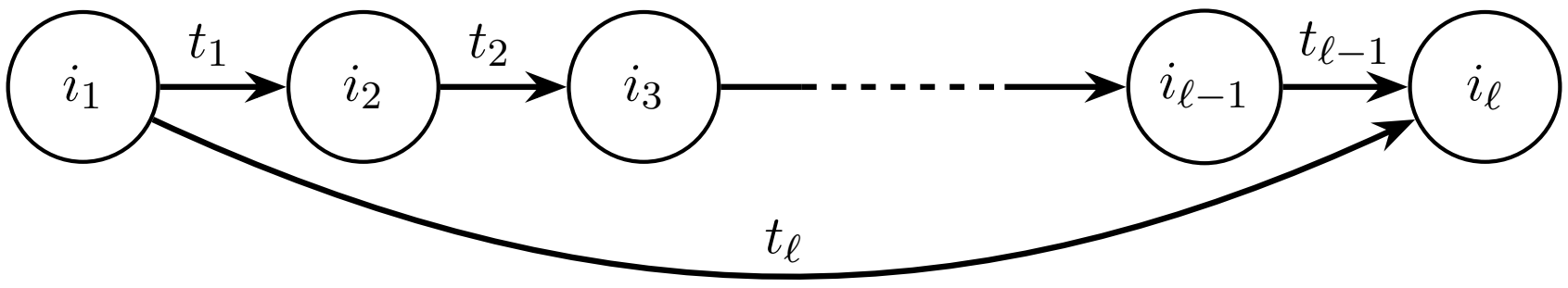

\paragraph{Step 2/5: Construction of $\bm{u_2}$.} Let $\preccurlyeq$ be a total order on the alphabet $\{1,\ldots,d\}$ such that 
\begin{equation}\label{eq:proofIII_step2_order}
    i_1 \prec \ldots \prec i_\ell.
\end{equation}
(Such an order exists since the cycle $\Ccal_1$ contains at most one occurrence of each letter by ($\star$).) Let $u_2 = \ord(U,\preccurlyeq)$, and $\G_2$ be the coincidence digraph of $(x, \theta, U, u_2)$.
By Lemma~\ref{lemma:basic_properties_digraph_coincidence}, Assertion~2, except maybe for the direction of their arrows, $\G_1$ and $\G_2$ coincide. In particular, the digraph $\G_2$ contains the arrows $e_1,\ldots,e_\ell$ which are now directed according to $\preccurlyeq$. 
Therefore, for every $k \in \{1,\ldots,\ell-1\}$, the arrow $e_k$ is directed from $i_k$ to $i_{k+1}$; while the arrow $e_\ell$ is directed from $i_1$ to $i_\ell$ (see Figure~\ref{Fig:proofIII_G2}).


\noindent (Although it is not useful in the proof, observe that the words $u_1$ and $u_2$ do not depend on $\eps$.)

\paragraph{Step 3/5: Construction of $\bm{\theta'}$.}

Leaving $x=(x_1,\ldots,x_d)$ unchanged, we are going to slightly modify $\theta$ in order to wisely desynchronize the impacts encoded by $U$. Specifically, let $\theta'\in (\R_{>0})^d$ such that:
\begin{enumerate}
    \item[(C1)] The ratios $\theta_i/\theta'_i$ are strictly larger than $1$, but sufficiently close to $1$ to have:
    \begin{itemize}
        \item[(C1.a)] $\theta'\in B(\theta,\eps)$,
        \item[(C1.b)] for every $i\in\{1,\ldots,d\}$, 
        \[
            \frac{\theta_i}{\theta'_i}-1<\min\Big(\frac{\delta t}{4T}, \frac{x_{i_1}}{\theta_{i_1}t_\ell}\Big)
        \]
        where:
        \begin{itemize}
            \item[-] $T$ is the time of the first impact of a ball launched with parameters $(x,\theta)$ that is not encoded by a letter or a quantum state in $U$.  
            \item[-]  $\delta t$ is, as in the proof of Lemma~\ref{lemmaII:langage_et_ordre}, the smallest nonzero duration separating two impact times $t,t' \leq T$.
        \end{itemize}
        (Note that this inequality~(C1.b) is possible because $x_{i_1}$ was chosen positive in the beginning of the proof.)
    \end{itemize}
    \item[(C2)] The ratios $\theta_i/\theta'_i$ are ordered following $\preccurlyeq$. Specifically, for every $i,j \in \{1,\ldots,d\}$, we have
    \[
        \frac{\theta_i}{\theta'_i}<\frac{\theta_j}{\theta'_j} \;\iff\; i \prec j.
    \]
    \item[(C3)] The ratio difference $\theta_{i_\ell}/\theta'_{i_\ell} - \theta_{i_1}/\theta'_{i_1}$, although larger than  $\theta_{i_2}/\theta'_{i_2} - \theta_{i_1}/\theta'_{i_1}$ (since $i_1 \prec i_2 \prec i_\ell$), is controlled by the latter  as follows:
    \[
        \frac{\theta_{i_\ell}}{\theta'_{i_\ell}}-\frac{\theta_{i_1}}{\theta'_{i_1}} < \frac{t_1}{t_\ell}\Big(\frac{\theta_{i_2}}{\theta'_{i_2}}-\frac{\theta_{i_1}}{\theta'_{i_1}}\Big).
    \]
    \item[(C4)] We have $x \in \init(\theta')$.
\end{enumerate}

\begin{lemma}\label{lemma:proofIII_theta'exists}
It is possible to choose a momentum $\theta'\in(\R_{>0})^d$ that satisfies Conditions~(C1), (C2), (C3) and~(C4) simultaneously. 
\end{lemma}

\begin{proof}
We start by choosing $\theta'$ sufficiently close to $\theta$ so Condition~(C1) is satisfied. Then one slightly increases or decreases each $\theta'_i$ in a way that Condition~(C1) is still satisfied, and so that the ratios $\theta_i/\theta'_i$ are ordered according to Condition~(C2). Finally, once the ratios are correctly ordered, one again slightly increases or decreases the $\theta'_i$ in a way that Conditions~(C1) and~(C2) are still satisfied, and so that the difference between some consecutive ratios is arbitrarily small. More precisely, by leaving unchanged the particular ratio difference $\theta_{i_2}/\theta'_{i_2}-\theta_{i_1}/\theta'_{i_1}$, but making arbitrarily small all the other differences of consecutive ratios, one can obtain, for every $\eta>0$, a new momentum $\theta'$ satisfying both Conditions~(C1) and~(C2), and being such that
\[
    \frac{\theta_{i_\ell}}{\theta'_{i_\ell}}-\frac{\theta_{i_2}}{\theta'_{i_2}} < \eta\Big(\frac{\theta_{i_2}}{\theta'_{i_2}}-\frac{\theta_{i_1}}{\theta'_{i_1}}\Big).
\]
Then, since
\[
    \frac{\theta_{i_\ell}}{\theta'_{i_\ell}}-\frac{\theta_{i_1}}{\theta'_{i_1}} =  \frac{\theta_{i_\ell}}{\theta'_{i_\ell}}-\frac{\theta_{i_2}}{\theta'_{i_2}} + \frac{\theta_{i_2}}{\theta'_{i_2}}-\frac{\theta_{i_1}}{\theta'_{i_1}}< (1+\eta)\Big(\frac{\theta_{i_2}}{\theta'_{i_2}}-\frac{\theta_{i_1}}{\theta'_{i_1}}\Big),
\]
by doing this process with a $\eta$ sufficiently small so $1+\eta<t_1/t_\ell$ (we recall that $t_1/t_\ell >1$ by \eqref{eq:proofIII-refmin}), one obtains a momentum $\theta'$ satisfying the three Conditions~(C1), (C2) and~(C3). 

Finally, observe that Conditions~(C1), (C2), and~(C3) actually define an open set, so we can still slightly modify one by one the coordinates $\theta'_1,\ldots,\theta'_d$ such that, for every $i \in \{2,\ldots,d\}$, the impact times on the faces encoded by $i$ do not coincide with the impact times on any face encoded by $j \in \{1,\ldots,i-1\}$. 
Indeed, once the coordinates $\theta'_1,\ldots,\theta'_{i-1}$ are fixed, so are the impact times on the faces $1,\ldots,i-1$, which form a countable set denoted by $\Tcal$.
By choosing $\theta'_i$ not in the countable set
\[
    \Big\{\frac{k - x_i}{\tau} \;\Big|\; k \in \N_{>0}, \; \tau \in \Tcal\Big\},
\]
we ensure that there is no $\tau \in \Tcal$ such that $x_i + \tau\theta'_i \in \N$; in other words, that the ball never hits a face encoded by $i$ at a time $\tau \in \Tcal$.
With these precautions, we have $x \in \init(\theta')$, and the proof of Lemma~\ref{lemma:proofIII_theta'exists} is complete.
\end{proof}

Conditions~(C1), (C2), (C3) and~(C4) have been chosen to ensure that the following lemma (as well as additional properties explained in Step 4) holds.

\begin{lemma}\label{lemma:proofIII_premier_conglomerat}
Let $\theta' \in (\R_{>0})^d$  satisfying~(C1), (C2), (C3) and~(C4). The trajectory of a ball launched with parameters $(x,\theta')$ has the following properties:
\begin{enumerate}
    \item The ball never hits an intersection of several faces. 

    \item Let $k \in \N_{>0}$. If a face was impacted for the $k$-th time at time $t \in \R_{>0}$ by a ball launched with parameters $(x,\theta)$, then it is impacted for the $k$-th time at a time $\tau > t$ by a ball launched with parameters $(x,\theta')$. Moreover, if $t < T$, then $\tau \in (t,t+\delta t /4)$.  

    \item The first $m$ impacts of a ball launched with parameters $(x,\theta')$ are encoded by $u_2$. 
\end{enumerate}
\end{lemma}

\begin{remark}
Lemma~\ref{lemma:proofIII_premier_conglomerat} is to be understood as follows. If we draw the timeline of the first $m$ impacts of a ball launched with the new parameters $(x,\theta')$, we still ``discern'' the original quantum billiard word $U$. Indeed, the faces are hit in an order compatible with $U$ (rigorously: the word they form is a determination of $U$), and each accumulation area corresponds to the desynchronization of a quantum state (rigorously: two impacts originate from the same quantum state if and only if they occur in an interval of time strictly smaller than $\delta t/4$).
\end{remark}

\begin{proof}
Assertion~1 is an immediate consequence of~(C4).
We now prove Assertions~2. Let $k \in \N_{>0}$. First, it follows from a quick calculus (already done to establish Equation~\eqref{eq:prooflemmaIVdelay}) that for every $i \in \{1,\ldots,d\}$, and for every $k \in \N_{>0}$, if $t$ denotes the time of the $k$-th impact of a ball launched with parameters $(x,\theta)$ on a face encoded by $i$, then the $k$-th impact of a ball launched with parameters $(x,\theta')$ on a face $i$ occurs at
\[
    \tau = \frac{\theta_i}{\theta'_i}\,t. 
\]

Now, denote by $t^1 \leq \ldots \leq t^m$ the impact times on the first $m$ faces by a ball launched with parameters $(x,\theta)$. (Beware not to confuse them with the $t_1,\ldots,t_\ell$ labeling the edges of the cycle $\Ccal_1$, introduced in Step~1, and which will be needed again in Step~4). Note that since a finite quantum word does not cut quantum states, we have $t^m < T$. 

Denote by $j^1\cdots j^m$ the letters forming the word $u_2$. For every $k \in \{1,\ldots,m\}$, we set 
\[
    \tau^k = \frac{\theta_{j^k}}{\theta'_{j^k}}\, t^k. 
\]

Observe that since $\theta_i/\theta'_i>1$ for all $i \in \{1,\ldots,d\}$ (by Condition~(C1.a)), all the  impact times of a ball launched with parameters $(x,\theta')$ are positively delayed with respect to those of a ball launched with parameters $(x,\theta)$. We claim furthermore that, for the first $m$ impacted faces, these delays are all strictly smaller than $\delta t/4$. Indeed, for every $k \in \{1,\ldots,m\}$, we have
\[
    \tau^k \;=\; \frac{\theta_{j^k}}{\theta'_{j^k}}\, t^k \;=\;  \ds \Big(1 - 1 + \frac{\theta_{j^k}}{\theta'_{j^k}}\Big) \, t^k \;<\; \ds t^k + \frac{\delta t}{4T}\, t^k \;<\; \ds t^k + \frac{\delta t}{4},
\]
where the last two inequalities come from Condition~(C1.b) and the inequality $t^k<T$.

\noindent This calculus settles the proof of Assertion~2. It also has the following consequences.
\begin{enumerate}
    \item It follows from the definition of $\delta t$ that $t^m + \delta t/4 <T$, hence $\tau^k < T$ for every $k \in \{1,\ldots,m\}$. Furthermore, a ball launched with parameters $(x,\theta')$ will have no other impact before $T$.

    \item For every $k,l \in \{1,\ldots,m\}$, if $t^k<t^l$, then $\tau^k<\tau^l$. Otherwise, if $t^k = t^l$,  then we have $\tau^k < \tau^l$ if and only if $j^k \prec j^l$ by Condition~(C2), which in this case is equivalent to $k<l$, since $u_2=j^1\cdots j^m = \ord(U,\preccurlyeq)$.
\end{enumerate}
Therefore, the first $m$ impact times of a ball launched with parameters $(x,\theta')$ are
$\tau^1 < \ldots < \tau^m$, and these impacts are encoded by $u_2$.
The proof of Lemma~\ref{lemma:proofIII_premier_conglomerat} is complete.
\end{proof}


\paragraph{Step 4/5: Construction of the starting position $\bm{x'}$.} We now fix $\theta' \in (\R_{>0})^d$ that satisfies Conditions~(C1), (C2), (C3) and~(C4). 
Let 
\[
    \begin{array}{ll}
        \ds \tau_a = \frac{\theta_{i_1}}{\theta'_{i_1}} \, t_\ell, & \ds \qquad \tau_b = \frac{\theta_{i_\ell}}{\theta'_{i_\ell}} \, t_\ell,\\
        \\
        \ds \tau_c = \frac{\theta_{i_1}}{\theta'_{i_1}} \, t_1, & \ds \qquad \tau_d = \frac{\theta_{i_2}}{\theta'_{i_2}} \, t_1,
    \end{array}
\]
where $i_1$, $i_2$, $i_\ell$, $t_1$, and $t_\ell$ were introduced in Step~1 to denote the vertices and the edge labels of the cycle $\Ccal_1$ associated with the determination $u_1$ of $U$.
It stems from their definitions that  $(\tau_a, \tau_b, \tau_c, \tau_d)$ are  the  times at which the faces $(i_1,i_\ell,i_1,i_2)$, which were hit at times $(t_\ell,t_\ell,t_1,t_1)$ by a ball launched with parameters $(x,\theta)$, are now hit by a ball launched with parameters $(x,\theta')$.
By Lemma~\ref{lemma:proofIII_premier_conglomerat}, and since $t_\ell<t_1$ by Assumption~\eqref{eq:proofIII-refmin}, we thus have
\[
    \begin{cases}
        \tau_a < \tau_b < \tau_c < \tau_d,\\
        \tau_b - \tau_a <\delta t/4,\\
        \tau_d - \tau_c < \delta t/4,\\
        \tau_c - \tau_b > 3\delta t/4.
    \end{cases}
\]
The aim of Step~4 is to justify that we can modify the starting position $x$ into $x'$, in order to delay the impacts on the faces $i_1$ by a constant $\delta\tau$ that satisfies
\[
    \begin{cases}
        \tau_a + \delta \tau > \tau_b,\\
        \tau_c + \delta \tau < \tau_d.
    \end{cases}
\]
Our construction will crucially rely on Condition~(C3) from Step~3.

Let
\[
    \delta^- = \theta'_{i_1}(\tau_b-\tau_a) \qquad\text{ and }\qquad \delta^+ = \min\Big(x_{i_1},\theta'_{i_1}(\tau_d-\tau_c)\Big).
\]

\begin{lemma}\label{lemma:proofIII_amplitude_delta}
We have $\delta^- < \delta^+$.
\end{lemma}
 
\begin{proof}
Since $\delta^+$ is the minimum of two quantities, we have to establish the two following inequalities: $\theta'_{i_1}(\tau_b - \tau_a)<x_{i_1}$, and, since $\theta'_{i_1}$ is positive, $\tau_b - \tau_a < \tau_d - \tau_c$.
For the first inequality, we write
\[
    \begin{array}{rcll}
        \theta'_{i_1}(\tau_b -\tau_a) &=& \ds \theta'_{i_1} t_\ell\Big(\frac{\theta_{i_\ell}}{\theta'_{i_\ell}} -\frac{\theta_{i_1}}{\theta'_{i_1}}\Big)\\
        \\
        &=& \ds \theta'_{i_1} t_\ell\left(\Big[\frac{\theta_{i_\ell}}{\theta'_{i_\ell}}-1\Big] - \Big[\frac{\theta_{i_1}}{\theta'_{i_1}}-1\Big]\right)\\
        \\
        &<& \ds \theta'_{i_1} t_\ell \Big(\frac{\theta_{i_\ell}}{\theta'_{i_\ell}}-1\Big) & \text{(by C1.a)}\\
        \\
        &<& \ds \theta'_{i_1} t_\ell \frac{x_{i_1}}{\theta_{i_1} t_\ell} & \text{(by C1.b)}\\
        \\
        &<& x_{i_1} & \text{(by C1).}
    \end{array}
\]
For the second inequality, we write
\[
    \tau_b-\tau_a \;=\; t_\ell\Big(\frac{\theta_{i_\ell}}{\theta'_{i_\ell}} - \frac{\theta_{i_1}}{\theta'_{i_1}}\Big) \;<\; t_1\Big(\frac{\theta_{i_2}}{\theta'_{i_2}} - \frac{\theta_{i_1}}{\theta'_{i_1}}\Big) \;=\; \tau_d-\tau_c,
\]
where the middle inequality stems from Condition~(C3).
\end{proof}

Now, let $\delta \in (\delta^-, \delta^+)$, and set  $x' = (x'_1,\ldots,x'_d)$ with $x'_{i_1} = x_{i_1} - \delta$, and  $x'_j = x_j$ for every $j \neq i_1$.  
It follows from the definition of $\delta^+$ that $x \in (0,1)^d$.

Observe that replacing the parameters $(x, \theta')$ by $(x', \theta')$ only affects the impact times on the faces encoded by $i_1$, which are delayed by a constant
\begin{equation}\label{eq:proofIIIstep4_delaysonlyi1}
    \delta\tau = \frac{\delta}{\theta'_{i_1}} >0.    
\end{equation}
In particular, since there are uncountably many possible choices for $\delta \in (\delta^-, \delta^+)$, we can always choose $\delta$ such that the new impact times on $i_1$ do not coincide with the (countably many) impact times on the faces $j \neq i_1$. After such a choice, $x'$ inherits from $x$ the property of being in $\init(\theta')$ $(\star \star)$. 

The next lemma asserts that changing the starting position from $x$ to $x'$ delays the impact times on $i_1$ exactly as desired. 

\begin{lemma}\label{lemma:proofIII_desired_delay}
We have  $\tau_a + \delta\tau > \tau_b$ and $\tau_c + \delta \tau < \tau_d$.  
\end{lemma}

\begin{proof}
We have 
\[
    \tau_a + \delta\tau  \;=\; \tau_a + \frac{\delta}{\theta'_{i_1}} \;>\; \tau_a + \frac{\delta^-}{\theta'_{i_1}} \;=\; \tau_b.
\]
Similarly, we have
\[
    \tau_c + \delta \tau \;=\; \tau_c + \frac{\delta}{\theta'_{i_1}} \;<\;  \tau_c + \frac{\delta^+}{\theta'_{i_1}} \;\leq\; \tau_d.
\]
\end{proof}

\paragraph{Step 5/5: Final argument.}

Denote by $u_3$ the finite word encoding the first $m$ impacts of a ball launched with parameters $(x',\theta')$. Since $x' \in \init(\theta')$ by $(\star \star)$, we already have that $u_3 \in \lan(\theta')$. The aim of Step~5 is to prove that $u_3$ is an unordered determination of $U$. We first prove that $u_3$ is a determination of $U$.

\begin{lemma}\label{lemma:proofIII_conglomerats_finaux}
\emph{1.} Let $k \in \N_{>0}$. If a face was hit for the $k$-th time at time $t \in \R_{>0}$ by a ball launched with parameters $(x,\theta)$, then it is hit for the $k$-th time at time $\tau' > t$ by a ball launched with parameters $(x',\theta')$. Moreover, if $t < T$, then $\tau' \in (t,t+\delta t /2)$.\\
\emph{2.} As a consequence, the word $u_3$ is a determination of $U$.
\end{lemma}

\begin{proof}
Assertion~1 comes from the fact that the impact times of a ball launched with parameters $(x',\theta')$ are the same as those of a ball launched with parameters $(x,\theta')$, except for the impact times on the faces $i_1$ which are delayed by the constant $\delta \tau$. But a quick calculus shows that $\delta \tau < \delta t/4$. Indeed, we have 
\[
    \delta \tau = \frac{\delta}{\theta'_{i_1}} < \frac{\delta^+}{\theta'_{i_1}} \leq \tau_d - \tau_c < \frac{\delta t}{4}.
\]
Assertion~1 then follows from Lemma~\ref{lemma:proofIII_premier_conglomerat}, Assertion~2.

Furthermore, it follows from Lemma~\ref{lemma:proofIII_conglomerats_finaux}, Assertion~1, and from the definition of $\delta t$ that, for every $t <T$ for which at least one face is hit by a ball launched with parameters $(x, \theta)$, the set of the faces hit by such a ball at time $t$ and the set of faces hit by a ball launched with parameters $(x', \theta')$ during the time interval $(t, t+\delta t/2)$ coincide. Therefore, every letter that appears in $U$ also appears in $u_3$ at the same position, and every quantum states $V = \overline{j_1\ldots j_k}$ that appears in $U$ also appears in $u_3$, at the same position, but under the form of a finite word $v \in V$.
The proof of Lemma~\ref{lemma:proofIII_conglomerats_finaux} is complete.
\end{proof}

It remains to prove the next lemma.

\begin{lemma}\label{lemma:proofIII_u3unordered}
The word $u_3$ is an unordered determination of $U$.
\end{lemma}

\begin{proof}
Denote by $\G_3$ the coincidence digraph of $(x, \theta, U, u_3)$. (This coincidence digraph exists since $u_3$ is a determination of $U$.) 
First, by Lemma~\ref{lemma:basic_properties_digraph_coincidence}, Assertion~2, if we ignore the orientation of their edges, the graphs $\G_3$ and $\G_1$ coincide. Therefore, $\G_3$ contains the non-oriented cycle $(i_1,\ldots,i_\ell)$, whose edges are still called $e_1,\ldots,e_\ell$. 
We claim that the orientation of $e_1,\ldots,e_\ell$ in $\G_3$  are exactly as in $\G_1$, and thus, form a directed cycle.

Indeed, for every $k \in \{2,\ldots, \ell-1\}$, the edge $e_k$  is oriented from $i_k$ to $i_{k+1}$ in $\G_1$ and, by definition of $\preccurlyeq$, in $\G_2$ as well. Therefore, in the subword of $u_2$ that encodes the quantum state occurring at time $t_k$, the letter $i_k$ precedes the letter $i_{k+1}$. 
It then follows from Lemma~\ref{lemma:proofIII_premier_conglomerat} that during the time interval $(t_k,t_k+\delta t/4)$, a ball launched with parameters $(x, \theta')$ impacts the face $i_k$ before the face $i_{k+1}$. Since $i_k,i_{k+1} \neq i_1$ by Assumption ($\star$), the same assertion holds for a ball launched with parameters  $(x',\theta')$. Therefore, in the subword of $u_3$ that encodes the quantum state occurring at time $t_k$, the letter $i_k$ precedes the letter $i_{k+1}$. Hence the edge $e_k$ is oriented from $i_k$ to $i_{k+1}$ in $\G_3$.

Finally, it remains to determine the orientation of the edges $e_1$ and $e_\ell$ in $\G_3$. We claim that $e_\ell$ is oriented from $i_\ell$ to $i_1$, and $e_1$ from $i_1$ to $i_2$. Indeed, 
the edge $e_\ell$ is oriented from $i_\ell$ to $i_1$ in $\G_3$ if and only if the face $i_\ell$ is hit before the face $i_1$ during the time interval $(t_\ell, t_\ell+\delta t/2)$ by a ball launched with parameters $(x',\theta')$. But the exact times of these two impacts are $\tau_a + \delta \tau$ and $\tau_b$ respectively, and we have $\tau_a + \delta \tau > \tau_b$ by Lemma~\ref{lemma:proofIII_desired_delay}. Therefore, $e_\ell$ is oriented from $i_\ell$ to $i_1$.
Similarly, the edge $e_1$ is oriented from $i_1$ to $i_2$ in $\G_3$ if and only if the face $i_1$ is hit before the face $i_2$ during the time interval $(t_1, t_1+\delta t/2)$ by a ball launched with parameters $(x',\theta')$. But the exact times of these two impacts are $\tau_c+ \delta \tau$ and $\tau_d$ respectively, and we have $\tau_c + \delta \tau < \tau_d$. Therefore $e_1$ is oriented from $i_1$ to $i_2$.

Finally, the edges  $e_1,\ldots,e_\ell$ have the same orientation in $\G_3$ than in $\G_1$, and thus form a directed cycle. Therefore, by Lemma~\ref{lemma:basic_properties_digraph_coincidence}, Assertion~3, the word $u_3$ is not an ordered determination of $U$. The proof of Lemma~\ref{lemma:proofIII_u3unordered} is complete. 
\end{proof}

\noindent In conclusion, we proved that the word $u_3$ is an unordered determination of $U$ that nevertheless belongs to  $\lan(\theta')$, for a certain $\theta' \in \boul(\theta,\eps)$. 
The proof of Lemma~\ref{lemmaIII:Unordered_still_in_vicinity} is complete.

%
%

\paragraph{Acknowledgements.} This work was conducted by the authors from June 2025 to June 2026. It was partially supported by Centro de Modelamiento Matemático (CMM) BASAL  fund FB210005 for center of excellence from ANID-Chile.


\small
\bibliography{biblio}
\bibliographystyle{alpha}

\end{document}